\documentclass[10pt,letterpaper]{article}
\usepackage[T1]{fontenc}
\usepackage[utf8]{inputenc}
\usepackage[letterpaper,margin=1in]{geometry}
\usepackage{amsmath,amssymb,amsthm,mathtools,mathrsfs}
\usepackage{microtype}
\usepackage{graphicx}
\usepackage{tikz}
\usepackage{tikz-cd}
\usepackage{comment}
\usetikzlibrary{arrows.meta}
\usepackage{enumitem}
\usepackage{xurl}
\usepackage[colorlinks=true,allcolors=blue,bookmarksnumbered=true]{hyperref}
\hypersetup{pdftitle={Uniform bounds for singularities of curves in abelian varieties},pdfauthor={Paolo Dolce and Francesco Zucconi}}
\numberwithin{equation}{section}
\newtheorem{theorem}{Theorem}[section]
\newtheorem{lemma}[theorem]{Lemma}
\newtheorem{proposition}[theorem]{Proposition}
\newtheorem{corollary}[theorem]{Corollary}
\theoremstyle{definition}
\newtheorem{definition}[theorem]{Definition}
\newtheorem{remark}[theorem]{Remark}
\theoremstyle{plain}
\newtheorem{mainthm}{Theorem}

\newcommand{\CC}{\mathbb C}
\newcommand{\PP}{\mathbb P}
\newcommand{\ZZ}{\mathbb Z}
\newcommand{\RR}{\mathbb R}
\newcommand{\QQ}{\mathbb Q}
\newcommand{\OO}{\mathcal O}
\DeclareMathOperator{\mult}{mult}
\DeclareMathOperator{\ord}{ord}
\DeclareMathOperator{\Pic}{Pic}

\title{Uniform bounds for singularities of curves in abelian varieties}
\author{Paolo Dolce \and Francesco Zucconi}
\date{}

\newcommand{\Addresses}{
  \bigskip
  \footnotesize

  P.~Dolce, \textsc{Westlake University, Institute for Theoretical Sciences, China}\par\nopagebreak
  \textit{E-mail address}: \texttt{dolce@westlake.edu.cn}

  \bigskip
  
F.~Zucconi, \textsc{Universit\`a degli Studi di Udine, Italy}\par\nopagebreak
  \textit{E-mail address}: \texttt{francesco.zucconi@uniud.it}
}

\begin{document}
\maketitle
\begin{abstract}
Let $C$ be a reduced irreducible curve of geometric genus $g\ge2$ and degree $N=L\cdot C$ in a polarized complex abelian variety $(A,L)$. We prove that its maximum multiplicity $M(C)$ and its maximum local $\delta$-invariant grow at most polylogarithmically in $N$, with constants and exponents depending only on $g$, uniformly over all ambient dimensions and polarizations. We obtain these bounds using the point-counting theorem of Binyamini, Novikov and Zak in the o-minimal structure $\RR_{\mathrm{rPfaff}}$. The dependence of the constants and exponents on $g$ is unspecified. Using a Wronskian on the normalization, we also prove the explicit inequality $M(C)^3\leq (243/2)N^2(g-1)$. 

The singularity bounds and the point-counting method yield several arithmetic applications. Over complex function fields, we prove a polylogarithmic GCD inequality for maps of bounded source genus whose image has geometric genus at least two, and an effective Vojta inequality for the blow-up, at any constant point, of a constant abelian variety containing no elliptic curves. On a fixed abelian variety over a number
field, we give polylogarithmic bounds in $N$ for torsion orders and total torsion multiplicity on curves of bounded genus and bounded field-of-definition degree. For an arithmetic progression of length $r$ in $A(\CC)$, the sum of the multiplicities of its distinct points lying on $C$ is $\ll_g(1+\log N+\log r)^{\kappa(g)}$, uniformly in the starting
point and the step.
\end{abstract}
\tableofcontents
\newpage

\section{Introduction}\label{sec:intro}
Multiplicity and the $\delta$-invariant capture different features of a curve singularity. The multiplicity $\mult_P(C)$ counts the intersection points near $P$ that appear when a general hyperplane through $P$ is slightly perturbed to meet $C$ transversely. The $\delta$-invariant $\delta_P(C)$ measures the defect of the local ring relative to its normalization, accounting for both the singularities of the individual branches and the way they meet. In general, bounded multiplicity does not bound the $\delta$-invariant.

We study how requiring $C$ to lie in an abelian variety restricts both invariants in terms of its degree and geometric genus. Let $(A,L)$ be a polarized complex abelian variety containing $C$, let $f\colon X\to C$ be the normalization, and put $g=g(X)$. Write
\[
 N=L\cdot C,\qquad M(C)=\max_{P\in C}\mult_P(C),\qquad \delta_{\max}(C)=\max_{P\in C}\delta_P(C).
\]
We assume $g\ge2$, since a curve of geometric genus one in $A$ is a smooth elliptic translate (Lemma~\ref{lem:branchcount}).

The elementary degree bound is $M(C)\le 2N$. Indeed, $L^{\otimes2}$ is base point free \cite[Theorem~6.5(a)]{SchnellAbelianVarieties}, so the assertion follows by intersecting $C$ with a divisor through the given point (Lemma~\ref{lem:trivial}). Noguchi and Winkelmann \cite[Theorem~1.1]{NoguchiWinkelmann2004} bound the contact order of $f$ with an ample divisor $D$ at a point of $X$ in terms of $g$, $\dim A$ and $D^{\dim A}$, provided $C\not\subset D$. For the multiplicity of the image curve, Yamanoi's estimate \cite[Proposition~5]{Yamanoi2015} gives, for every $\varepsilon>0$,
\begin{equation}\label{eq:earlier-intro}
 M(C)\le \varepsilon N+k_Y(A,L,\varepsilon)(g-1).
\end{equation}
Section~\ref{sec:previous} explains the relation between the source-point and image-point estimates and derives \eqref{eq:earlier-intro}. For fixed $(A,L)$ and $g$, the coefficient of $N$ can thus be made arbitrarily small. On certain abelian surfaces, Corvaja, Zannier and Zucconi \cite[Theorems~1.3 and~1.4]{CorvajaZannierZucconi2026} bound the multiplicity of an ordinary multiple point in terms of the geometric genus and the multiplicities of the other singular points, with at most one exceptional curve through the prescribed point in the case of Picard number one.

We improve the known multiplicity estimates in two ways. Theorem~\ref{thm:A} gives the sharper dependence on the degree. Using restricted-Pfaffian point counting, we bound both $M(C)$ and $\delta_{\max}(C)$ by powers of $1+\log N$, with multiplicative constants and exponents whose dependence on $g$ is unspecified. Theorem~\ref{thm:B} makes the genus dependence explicit in the multiplicity bound, at the cost of replacing polylogarithmic growth in $N$ by $N^{2/3}$. The genus enters through the factor $(g-1)^{1/3}$, with an absolute numerical constant. Both estimates hold for every $g\ge2$ and are uniform in the polarized target. Let us describe the main theorems in more detail:

\begin{mainthm}\label{thm:A}
For every integer $g\ge2$ there exist constants $k_{\mathrm{mult}}(g),k(g)>0$ and $\alpha(g)\ge1$ with the following property. Let $A$ be a complex abelian variety, let $L$ be an ample line bundle on $A$, and let $C\subset A$ be a reduced irreducible curve whose normalization has genus $g$. Write $N=L\cdot C$, $M(C)=\max_{P\in C}\mult_P(C)$ and $\delta_{\max}(C)=\max_{P\in C}\delta_P(C)$. Then
\begin{equation}\label{eq:fixedintro}
 M(C)\le k_{\mathrm{mult}}(g)(1+\log N)^{\alpha(g)},\qquad \delta_{\max}(C)\le k(g)(1+\log N)^{2\alpha(g)}.
\end{equation}
The constants are uniform in the normalization, the dimension of $A$ and the polarization type.
\end{mainthm}

We use the Abel--Jacobi map to turn the branch count at $P$ into a lattice-point count. With a point above $P$ as base point, every branch at $P$ gives an Abel--Jacobi class that maps to zero under the induced homomorphism. After passing to a principally polarized quotient and choosing Betti coordinates, each branch thus gives a lattice point in a linear image of the Abel--Jacobi curve.

We count these points using the theorem of Binyamini, Novikov and Zak. For sets definable in the o-minimal structure generated by restricted Pfaffian functions, it strengthens the Pila--Wilkie bound for rational points of height at most $H$ on the transcendental part to a polynomial in $\log H$ \cite[Theorem~1.8]{PilaWilkie2006}\cite[Theorem~1]{BinyaminiNovikovZak2024}. The two standard steps of the Pila--Wilkie method are to establish definability and to determine the algebraic part. Here we need a definable description of complexity bounded in terms of $g$ alone, and we show that the algebraic part is empty.

The Abel--Jacobi map is given locally by integrals of holomorphic differentials. Appendix~\ref{app:AJ-chart-bound} gives the details of the uniform Pfaffian bounds for these integrals sketched by Binyamini and Novikov \cite[\S~4.1, proof of Proposition~27]{BinyaminiNovikov2023}. We assemble the local descriptions in Betti coordinates using a bounded number of period shifts. To rule out an algebraic part, we use the abelian Ax--Lindemann theorem. A nonconstant semialgebraic arc would force the image curve in the quotient to be elliptic, whereas that curve generates an abelian variety of dimension at least two \cite[Theorem~5.4]{HabeggerPila2016}.

The same complexity bounds control how many branches can give the same lattice point. We bound the heights of the lattice points linearly in $N$, so the counting theorem gives a polylogarithmic bound for the number of branches in terms of $N$. Lemma~\ref{lem:branchcount} then gives the multiplicity bound.

The bound for the $\delta$-invariant rests on the local estimate of Proposition~\ref{prop:local}. For every $P\in C$ we prove
\[
 \delta_P(C)\le \binom{\mult_P(C)}{2}+(2g-3)(6g-7)\,r_P(C).
\]
Combining this with the multiplicity estimate in Lemma~\ref{lem:branchcount} gives
\[
 \delta_P(C)\le (14g^2-35g+22)\,r_P(C)^2.
\]
This uniform local estimate appears to be new. In particular, the genus alone bounds the $\delta$-invariant of a unibranch singularity, independently of the degree of $C$ and of the ambient abelian variety. In the sharper estimate the genus-dependent term is linear in $r_P(C)$. We use this in Corollary~\ref{cor:deltapower}.

In Theorem~\ref{thm:A} one may take $k(g)=(14g^2-35g+22)\,k_{\mathrm{mult}}(g)^2$. We now give the explicit multiplicity estimate.

\begin{mainthm}\label{thm:B}
Let $A$ be a complex abelian variety, let $L$ be an ample line bundle on $A$, and let $C\subset A$ be a reduced irreducible curve of geometric genus $g\ge2$. Put $N=L\cdot C$ and $M(C)=\max_{P\in C}\mult_P(C)$. Then
\begin{equation}\label{eq:powerintro}
 M(C)^3\le \frac{243}{2}\,N^2(g-1).
\end{equation}
In particular, for every $\varepsilon>0$,
\begin{equation}\label{q:powerintro1}
 M(C)\le \varepsilon N+\frac{18}{\varepsilon^2}(g-1).
\end{equation}
\end{mainthm}

Combining Theorem~\ref{thm:B} with the sharper local estimate of Proposition~\ref{prop:local} gives the effective bound of Corollary~\ref{cor:deltapower}, namely
\[
 \delta_{\max}(C)\le \frac{25}{2}N^{4/3}(g-1)^{2/3}+60N^{2/3}(g-1)^{7/3}.
\]
Indeed, the local estimate gives $\delta_{\max}(C)\le \tfrac12 M(C)^2+12(g-1)^2M(C)$, to which we apply \eqref{eq:powerintro}. For multiplicity, \eqref{q:powerintro1} shows that in the estimate \eqref{eq:earlier-intro} deduced from Yamanoi, one may take $k_Y(A,L,\varepsilon)=18/\varepsilon^2$ for every polarized target $(A,L)$.

The proof of Theorem~\ref{thm:B} in Section~\ref{sec:power} uses translation on $A$ to construct a Wronskian on $X$. The degree of its line bundle accounts for the factor $g-1$, while its vanishing over $P$ measures the sum of the branch multiplicities. For a related use of jets in Nevanlinna theory, see \cite[\S5(b), Lemma~5.21]{NoguchiWinkelmannYamanoi2004}.

There are situations in which the dependence on the degree disappears altogether. For $x_0\in f^{-1}(P)$, write $f-P=u\circ\alpha_{x_0}$, where $\alpha_{x_0}\colon X\hookrightarrow J(X)$ is the Abel--Jacobi map and $u$ maps onto the abelian subvariety generated by $C-P$. If $\ker u$ is finite, the points of $\alpha_{x_0}(f^{-1}(P))$ are torsion, and K\"uhne's uniform Manin--Mumford theorem \cite[Theorem~2]{Kuhne2024} bounds their number in terms of $g$. The isogeny is \'etale, so all branches are smooth. Intersection theory also bounds $\delta_P(C)$ in terms of $g$ in this case (Remark~\ref{rem:finitekernel}), which includes all curves of genus two.
Our applications concern GCD heights over complex function fields, torsion points on curves over number fields, and intersections with arithmetic progressions in $A(\CC)$.

Over the function field $\CC(B)$, the multiplicity bounds control how often a morphism $x\colon B\to A$ takes a prescribed value $P\in A(\CC)$. Write $G_P(x)$ for the number of such points counted with multiplicity, $h_L(x)=\deg_B x^*L$, and $b=g(B)$. If the image of $x$ has geometric genus at least two, Theorem~\ref{thm:gcd-bounds} gives
\[
 G_P(x)\ll_b (1+\log h_L(x))^{\alpha_{\max}(b)},
 \qquad
 G_P(x)\le 5h_L(x)^{2/3}(b-1)^{1/3}.
\]
The first estimate is polylogarithmic in the height, uniformly over all polarized targets and all $P$. The second makes the dependence on $b$ explicit and recovers the height exponent $2/3$ of Corvaja and Zannier's toric GCD inequality \cite[Corollary~2.3(i)]{CorvajaZannier2008}.

Gao proves an additive GCD inequality for arbitrary abelian varieties over function fields and centres of codimension at least two, with an error term that may depend on the function field \cite[Theorems~1.1 and~4.13]{Gao2026}. For a constant polarized target and a constant point $P$, Corollary~\ref{cor:gcd-exceptional} gives $G_P(x)\le\varepsilon h_L(x)+O_{b,\varepsilon}(1)$ outside an explicit exceptional set. The same error bound works for every base curve of genus $b$, every polarized target, and every $P$. On the blow-up at $P$, this yields a Vojta inequality whose exceptional set is a finite union of strict transforms of elliptic translates through $P$ (Corollary~\ref{cor:vojta}(ii)).

Over a number field, the same multiplicity estimate bounds both how many torsion points lie on a curve and how large their orders can be. Fix $A/k$, and let $C\subset A_{\bar k}$ range over curves of bounded geometric genus $g\ge2$ defined over extensions of $k$ of bounded degree. Corollary~\ref{cor:torsion} bounds the largest torsion order, the total multiplicity at torsion points, and the genus defect supported at those points by powers of $1+\log(L\cdot C)$, uniformly in the polarization $L$. Under these hypotheses, even the count with multiplicities grows at most polylogarithmically in the degree. Galateau and Mart\'inez give a quadratic bound for the unweighted count without either boundedness hypothesis \cite{GalateauMartinez2024}.

Finally, for $P,Q\in A(\CC)$ and an integer $r\ge1$, consider the arithmetic progression $\mathcal P_r(P,Q)=\{P+jQ\mid j\in\ZZ,\ 0\le j<r\}$. Applying Theorem~\ref{thm:A} point by point gives
\[
 \sum_{Z\in C\cap\mathcal P_r(P,Q)}\mult_Z(C)
 \le rM(C)\ll_g r(1+\log N)^{\alpha(g)}.
\]
Counting the points of the progression together gives, by Proposition~\ref{prop:progression-count},
\[
 \sum_{Z\in C\cap\mathcal P_r(P,Q)}\mult_Z(C)
 \ll_g (1+\log N+\log r)^{\kappa(g)}.
\]
Here $\kappa(g)$ depends only on $g$, and the sum runs over distinct points. The estimate is uniform in $P$ and $Q$, including steps of infinite order, and allows arbitrary gaps between the indices $j$ for which $P+jQ\in C$. The proof combines the bound for the format and degree of the Abel--Jacobi curve in Betti coordinates (Proposition~\ref{lem:AJcomplexity}) with the block form of the counting theorem of Binyamini, Novikov and Zak \cite[\S1.3, Theorem~2]{BinyaminiNovikovZak2024}. If all $r$ terms are distinct and lie on $C$, their number therefore satisfies $r\ll_g(1+\log N)^{\kappa(g)}$ (Corollary~\ref{cor:consecutive-progression}).

\paragraph{Funding.}
The first author is supported by the NSFC RFIS-I 2025, project titled \emph{``Interdisciplinary Perspectives in Diophantine Geometry: Analytic, Dynamical and Arithmetic Explorations''}, and by the Zhejiang Science and Technology Development Fund [2024] No.\ 28, project titled \emph{``New Perspectives in Diophantine Geometry''}.

\paragraph{Declaration on the use of AI.}
In preparing this paper, the authors used OpenAI's GPT models to
assist in checking the mathematical arguments, identifying prior work
that might overlap with their results, and refining the exposition
of their mathematical ideas.

\section{Singularities of embedded curves}\label{sec:prelim}
We first recall the local invariants of a curve singularity. For a curve in an abelian variety, we bound the multiplicity and the $\delta$-invariant at a point in terms of the geometric genus and the number of branches at that point. We then recall the contact estimate of Noguchi--Winkelmann and deduce a bound for the multiplicity of the image curve from a theorem of Yamanoi.

\subsection{Branches, multiplicity, and the \texorpdfstring{$\delta$}{delta}-invariant}\label{sec:branches}
Let $Y$ be a smooth complex projective variety, $L$ an ample line bundle, and $f\colon X\to C\subset Y$ the normalization of a reduced irreducible curve. We use analytic local rings at points $P\in C$: $\mathfrak m_P\subset\OO_{Y,P}$ denotes the maximal ideal, and $\ord_x$ the order of vanishing on $X$, with $\ord_x(0)=+\infty$.

By the local description of normalization, the points $x\in f^{-1}(P)$ correspond to the analytic branches of $(C,P)$. The restriction of $f$ to a small disc about $x$ normalizes the corresponding branch and is biholomorphic away from $P$ \cite[Ch.~II, \S7.3, after Theorem~(7.12)]{Demailly2012}. We write $g=g(C)$ for the genus of the normalization $X$. We refer to this geometric genus simply as the genus of $C$ and denote the arithmetic genus of $C$ by $p_a(C)$.

\begin{definition}\label{def:mult}
For $x\in f^{-1}(P)$, put
\[
 m_x(f):=\ord_x(\mathfrak m_P\OO_{X,x})=\min_k\ord_x(u_k\circ f),
\]
where $u_1,\ldots,u_s$ are any generators of $\mathfrak m_P$. The usual multiplicity of $C$ at $P$ is given by
\[
 \mult_P(C)=\sum_{x\in f^{-1}(P)}m_x(f).
\]
\end{definition}

The ideal-theoretic definition makes $m_x(f)$ independent of the generators and of the local parameter on $X$. In particular, $\mult_P(C)=1$ if and only if $C$ is smooth at $P$. The definition of $m_x(f)$ also applies to any nonconstant holomorphic map from a connected Riemann surface to $Y$. For $h\in\mathfrak m_P$ one has $\ord_x(h\circ f)\ge m_x(f)$. 

\begin{lemma}[Trivial multiplicity bound]\label{lem:trivial}
Let $m\ge 1$ be an integer. If $L^{\otimes m}$ is base point free, then $\mult_P(C)\le m\,L\cdot C$ for every $P\in C$.
\end{lemma}

\begin{proof}
The morphism defined by $|L^{\otimes m}|$ cannot contract $C$, since $L$ is ample. Hence there is a divisor $D\in|L^{\otimes m}|$ passing through $P$ and not containing $C$. If $h$ is a local equation of $D$ at $P$, then
\[
 m\,L\cdot C=\deg f^*D\ge\sum_{x\in f^{-1}(P)}\ord_x(h\circ f) \ge\mult_P(C),
\]
where the first inequality restricts the effective divisor to the fibre and the second follows from the definition of $m_x(f)$.
\end{proof}

\begin{definition}\label{def:delta}
Let $f\colon X\to C$ be the normalization of a reduced irreducible projective curve. For $P\in C$, put
\[
 r_P(C):=\# f^{-1}(P),\qquad \delta_P(C):=\dim_{\CC}\bigl((f_*\OO_X)_P/\OO_{C,P}\bigr),\qquad \delta_{\max}(C):=\max_{P\in C}\delta_P(C).
\]
\end{definition}

The pullback embeds $\OO_{C,P}$ in the product $(f_*\OO_X)_P=\prod_{x\in f^{-1}(P)}\OO_{X,x}$, since a germ vanishing on every branch vanishes on the reduced curve germ. The quotient has finite length. Its dimension is zero precisely when $C$ is smooth at $P$.

Taking Euler characteristics in the normalization sequence \cite[Tag 0C1R, (2) and (4)]{StacksProjectTag0C1R} gives
\begin{equation}\label{eq:genus}
 p_a(C)-g(C)=\sum_{P\in C}\delta_P(C).
\end{equation}
We shall use the inequalities
\begin{equation}\label{eq:mult-delta}
 r_P(C)\le\mult_P(C)\le\delta_P(C)+1.
\end{equation}
The first follows by summing the branch multiplicities, and the second follows from \cite[Theorem~2.1(1)--(2)]{DimcaGreuel2018}. For a reduced plane curve germ $D$ with branches $D_1,\ldots,D_r$, one also has \cite[Ch.~I, Lemma~3.32]{GreuelLossenShustin2007}
\begin{equation}\label{eq:branches}
 \delta(D)=\sum_{i=1}^r\delta(D_i)+\sum_{1\le i<j\le r}I(D_i,D_j).
\end{equation}
If $h_i,h_j$ are local equations in plane coordinates $u,v$, then $I(D_i,D_j)=\dim_{\CC}\CC\{u,v\}/(h_i,h_j)$.

\subsection{Curves in abelian varieties}\label{sec:local}
We retain the notation of the preceding subsection with $Y=A$ a complex abelian variety, so we have a fixed input $f\colon X\to C\subset A$. Let $V=T_0A$ and let $\exp_A\colon V\to A$ be the exponential map. Fix $P\in C$ and let $z\colon U\to V$ be the local inverse of $w\mapsto P+\exp_A(w)$ with $z(P)=0$. Linear coordinates $\lambda_1,\ldots,\lambda_n$ on $V$ give holomorphic coordinates $\lambda_i\circ z$ centred at $P$. Since each $d\lambda_i$ is invariant under lattice translations, it defines a unique holomorphic one-form $\theta_i$ on $A$ satisfying $\exp_A^*\theta_i=d\lambda_i$. This form is translation-invariant and satisfies $\theta_i|_U=d(\lambda_i\circ z)$.

\begin{lemma}\label{lem:branchcount}
We have $g\ge1$ and
\[
 \mult_P(C)\le r_P(C)+2g-2\qquad(P\in C).
\]
If $g=1$, the curve $C$ is a translate of an elliptic subvariety of $A$.
\end{lemma}

\begin{proof}
Choose an invariant one-form $\theta$ on $A$ with $f^*\theta\ne0$. Such a form exists since $f$ is nonconstant and the invariant forms span each cotangent space. In particular, $g\ge1$. In the coordinates above, $f^*\theta$ is a constant linear combination of the differentials of the coordinate functions of $f$. Thus $\ord_x(f^*\theta)\ge m_x(f)-1$ for every $x\in f^{-1}(P)$. Since the zero divisor of $f^*\theta$ has degree $2g-2$, we obtain
\[
 \mult_P(C)-r_P(C) =\sum_{x\in f^{-1}(P)}(m_x(f)-1)\le 2g-2.
\]
If $g=1$, choose $x_0\in X$ as the origin. By rigidity \cite[Cor.~2.2]{MilneAbelian1986}, $f-f(x_0)$ is a nonconstant homomorphism, so $C$ is a translate of its elliptic image.
\end{proof}

To bound $\delta_P(C)$ we pass to a general plane projection. The following observation lets us differentiate its local parametrizations.

\begin{lemma}\label{lem:euler}
Let $(\Gamma,0)\subset(\CC^2,0)$ be a reduced plane curve germ in coordinates $(z,w)$ with finite projection to the $z$-axis. Let $\nu\colon\widetilde\Gamma\to\Gamma$ be its normalization and write $\widetilde z=z\circ\nu$, $\widetilde w=w\circ\nu$. Since $\widetilde z$ is nonconstant on each normalization disc, we define the meromorphic function
\[
 q=\widetilde z\,\frac{d\widetilde w}{d\widetilde z} \quad\text{on }\widetilde\Gamma.
\]
Then the following hold.
\begin{itemize}
\item The function $q$ is holomorphic and vanishes on $\nu^{-1}(0)$.
\item The map $\Phi=(\widetilde z,q)\colon\widetilde\Gamma\to\CC^2$ is the normalization of its reduced image $\Gamma'$, and $\delta(\Gamma')=\delta(\Gamma)$.
\item Let $B$ be a branch of $\Gamma$ with tangent line $w=cz$, and let $\widetilde B$ be its normalization disc. In the target coordinates $(z,y)$, the tangent line to $\Phi(\widetilde B)$ is $y=cz$.
\end{itemize}
\end{lemma}

\begin{proof}
Fix $x\in\nu^{-1}(0)$ and let $e$ be the local degree of $\widetilde z$ at $x$. Choose a local parameter $s$ at $x$ such that $\widetilde z=s^e$. Then
\[
 q=s^e\,\frac{d\widetilde w/ds}{e s^{e-1}} =\frac{s}{e}\,\frac{d\widetilde w}{ds}.
\]
Thus $q$ is holomorphic at $x$ and $q(x)=0$.

Let $n$ be the degree of the projection of $\Gamma$ to the $z$-axis, and let $w_1(z),\ldots,w_n(z)$ be the Puiseux roots of its Weierstrass polynomial. On the sheet $w=w_i(z)$, the second coordinate of $\Phi$ is $q_i(z)=z w_i'(z)$. For $i\ne j$, the series $w_i-w_j$ is nonzero and has positive order. If its leading term is $a z^\lambda$, then the leading term of $q_i-q_j=z(w_i-w_j)'$ is $\lambda a z^\lambda$. Hence
\begin{equation}\label{eq:equal_orders}
 \ord_z(q_i-q_j)=\ord_z(w_i-w_j)\qquad(i\ne j).
\end{equation}
In particular, the $q_i$ are pairwise distinct, so $\Phi$ is generically one-to-one. It is finite onto its image because its first coordinate $\widetilde z$ is finite. Since $\widetilde\Gamma$ is normal, $\Phi$ induces the normalization of $\Gamma'$. Thus $\Gamma$ and $\Gamma'$ have the same number $b$ of branches, and the Puiseux roots of $\Gamma'$ are $q_1(z),\ldots,q_n(z)$.

Let $W(z,w)$ be the Weierstrass polynomial defining $(\Gamma,0)$, monic of degree $n$ in $w$. Its discriminant with respect to $w$ is a holomorphic function of $z$ satisfying
\[
 \ord_{z=0}\bigl(\operatorname{Disc}_w W(z,w)\bigr) =\mu(\Gamma)+n-1,
\]
where $\mu(\Gamma)$ is the Milnor number at the origin \cite[Appendix, no.~1]{Pham1973}. Using $\mu=2\delta-b+1$ \cite[Ch.~I, Prop.~3.35]{GreuelLossenShustin2007} and the product formula for the discriminant, we obtain
\[
 2\delta(\Gamma)+n-b =2\sum_{i<j}\ord_z(w_i-w_j).
\]
The same identity holds for $\Gamma'$ with $q_i$ in place of $w_i$. Equation \eqref{eq:equal_orders} therefore gives $\delta(\Gamma')=\delta(\Gamma)$.

Finally, let $B$ be a branch of $\Gamma$ with tangent line $w=cz$. In the parameter $s$ on $\widetilde B$ chosen above, we have $\widetilde z=s^e$ and $\widetilde w=c s^e+O(s^{e+1})$. Hence
\[
 q=\frac{s}{e}\,\frac{d\widetilde w}{ds} =c s^e+O(s^{e+1}).
\]
Thus the parametrization $(z,y)=(\widetilde z,q)$ of $\Phi(\widetilde B)$ has leading term $s^e(1,c)$, and its tangent line is $y=cz$.
\end{proof}
We now return to the curve $C\subset A$ and seek an upper bound for $\delta_P(C)$, the contribution of a single point $P$ to the genus defect $p_a(C)-g$. If $g=1$, then $C$ is smooth by Lemma~\ref{lem:branchcount}, so $\delta_P(C)=0$. For $g\ge2$, the following proposition gives an explicit upper bound in terms of $g$, $\mult_P(C)$ and $r_P(C)$. 
\begin{proposition}\label{prop:local}
Assume $g\ge2$. For every $P\in C$, one has
\begin{equation}\label{eq:sharp}
 \delta_P(C)\le \binom{\mult_P(C)}{2}+(2g-3)(6g-7)\,r_P(C).
\end{equation}
In particular, with $k_{\mathrm{loc}}(g)=14g^2-35g+22$,
\begin{equation}\label{eq:local}
 \delta_P(C)\le k_{\mathrm{loc}}(g)\,r_P(C)^2 \le k_{\mathrm{loc}}(g)\,\mult_P(C)^2.
\end{equation}
\end{proposition}

\begin{proof}
Fix $P\in C$ and put $r=r_P(C)$. Let $z\colon U\to V$ be the local inverse of $w\mapsto P+\exp_A(w)$ taking $P$ to $0$. For a general linear projection $\ell\colon V\to\CC^2$, the restriction $p=(\ell\circ z)|_{C\cap U}$ induces a finite bimeromorphic map from $(C,P)$ onto a reduced plane curve germ $(D,0)$ \cite[Ch.~IV, Prop.~5.5.1(i)]{Teissier1982}. The two germs have the same normalization. Thus $D$ has $r$ branches, and the inclusion $\OO_{D,0}\subseteq\OO_{C,P}$ inside their common normalization gives $\delta_P(C)\le\delta(D)$.

Since $\ell$ is general, its kernel contains no tangent line of $z(C\cap U)$ at $0$. The leading term of each branch parametrization therefore survives projection, so $\mult_0(D)=\mult_P(C)$. Choose linear coordinates $(u,v)$ on the plane so that $u=0$ is transverse to every branch of $D$. The projection to the $u$-axis then has degree $m=\mult_0(D)=\mult_P(C)$.

The constant forms $\ell^*du$ and $\ell^*dv$ descend to invariant one-forms $\theta_u,\theta_v$ on $A$. Writing $\iota\colon C\hookrightarrow A$ for the inclusion, set
\[
 \alpha=(\iota\circ f)^*\theta_u,\qquad \beta=(\iota\circ f)^*\theta_v\qquad\text{in } H^0(X,K_X).
\]
Near $f^{-1}(P)$ write $\widetilde u=u\circ p\circ f$ and $\widetilde v=v\circ p\circ f$. Then $\alpha=d\widetilde u$ and $\beta=d\widetilde v$ there. Since $\widetilde u$ is nonconstant, $\alpha\ne0$ and $h=\beta/\alpha$ is a meromorphic function on $X$. If $h=c$ is constant, then $\widetilde v-c\widetilde u$ has zero differential near each $x\in f^{-1}(P)$ and vanishes at $x$. Hence $D$ is the line germ $v=cu$ and $\delta_P(C)=0$. We may therefore assume $h$ is nonconstant. Its pole divisor is bounded by the zero divisor of $\alpha$, whence $d:=\deg h\le 2g-2$.

Apply Lemma~\ref{lem:euler} with $\Gamma=D$ and $(z,w)=(u,v)$. The projection of $D$ to the $u$-axis is finite, and its normalization map is
\[
 p\circ f=(\widetilde u,\widetilde v)\colon \coprod_{x\in f^{-1}(P)}(X,x)\longrightarrow (D,0).
\]
Thus each disc $(X,x)$ parametrizes one branch of $D$. On these same discs, the lemma defines a second map
\[
 \Phi=(\widetilde u,q),\qquad q=\widetilde u\,\frac{d\widetilde v}{d\widetilde u} =\widetilde u\,h.
\]
Let $(D',0)$ be the reduced image of $\Phi$. This is the germ $\Gamma'$ of Lemma~\ref{lem:euler}, so $\Phi$ is its normalization map and $\delta(D')=\delta(D)$. Its projection to the $u$-axis still has degree $m$ and $u=0$ is transverse to every branch, so $\mult_0(D')=m$. Blow up the origin in the plane of $D'$, writing $y$ for the second coordinate. In the chart $(u,y/u)$, the strict transform of $D'$ is parametrized by $(\widetilde u,h)$. It meets the exceptional divisor at the points $(0,c)$, where $c$ runs over the distinct tangent slopes of $D'$. For each such $c$, let $\Gamma_c$ denote the germ of the strict transform of $D'$ at $(0,c)$. The blow-up formula \cite[Ch.~I, Prop.~3.34, equation~(3.4.5)]{GreuelLossenShustin2007} gives
\[
 \delta(D)=\binom m2+\sum_c\delta(\Gamma_c).
\]

Fix a tangent slope $c$ and put $t=y/u-c$. In the coordinates $(t,u)$ centred at $(0,c)$, the normalization of $\Gamma_c$ is given by
\[
 (h-c,\widetilde u)\colon \coprod_{\substack{x\in f^{-1}(P)\\ h(x)=c}}(X,x) \longrightarrow (\Gamma_c,0).
\]
Since $h$ is nonconstant on $X$, the function $h-c$ is nonconstant on each of these discs. Hence the projection of $\Gamma_c$ to the $t$-axis is finite.

Apply Lemma~\ref{lem:euler} with $\Gamma=\Gamma_c$ and $(z,w)=(t,u)$. On the normalization discs, $t$ pulls back to $h-c$ and $u$ to $\widetilde u$. Thus the lemma keeps $h-c$ as the first coordinate and replaces $\widetilde u$ by
\[
 (h-c)\frac{d\widetilde u}{d(h-c)} =(h-c)\frac{\alpha}{dh} =\frac{\alpha}{d\log(h-c)} =:k_c,
\]
where we used $d\widetilde u=\alpha$. The expression $(h-c)\alpha/dh$ defines a meromorphic function on all of $X$. Its restriction to each of the above discs is holomorphic and vanishes at its centre. The reduced image of these discs under $(h-c,k_c)$ is therefore the germ $\Gamma'$ of the lemma, and its $\delta$-invariant equals $\delta(\Gamma_c)$. Let $B_c$ be the reduced image of $(h,k_c)\colon X\to\PP^1\times\PP^1$. In the coordinate $t=h-c$ on the first factor, the transformed germ is a union of branches of $B_c$ at $(c,0)$ and has $\delta$-invariant $\delta(\Gamma_c)$. By \eqref{eq:branches} and the genus formula \eqref{eq:genus},
\[
 \delta(\Gamma_c)\le\delta_{(c,0)}(B_c)\le p_a(B_c).
\]

The differential $d\log(h-c)$ has simple poles at the distinct zeros and poles of $h-c$, hence at most $2d$ poles. Its zero divisor has degree at most $2g-2+2d$. Since $\alpha$ is holomorphic, this bounds the pole degree of $k_c$. Moreover, $k_c$ vanishes above $c$ and is generically nonzero, so it is nonconstant. The two projections of $B_c$ therefore have degrees at most $d$ and $2g-2+2d$, respectively. The arithmetic genus of a curve of bidegree $(a,b)$ in $\PP^1\times\PP^1$ is $(a-1)(b-1)$, whence
\[
 \delta(\Gamma_c)\le(d-1)(2g-3+2d)\le(2g-3)(6g-7).
\]
There are at most $r$ distinct tangent slopes, which proves \eqref{eq:sharp}. Finally, Lemma~\ref{lem:branchcount} gives $m\le r+2g-2$. Since $r\ge1$,
\[
 \binom{r+2g-2}{2}\le \binom{2g-1}{2}r^2,\qquad \binom{2g-1}{2}+(2g-3)(6g-7)=14g^2-35g+22.
\]
Together with $r\le\mult_P(C)$, this proves \eqref{eq:local}.
\end{proof}

\begin{remark}
One can also obtain a bound of the form $\delta_P(C)\le b(g)\,r_P(C)^2$ by semicontinuity. Indeed, smooth curves of genus $g$ with one or two distinct marked points and a pair of holomorphic differentials vary in a family of finite type. Taking the formal primitives of the differentials, with zero constant term at each marked point, yields a family of plane parametrizations. On the locus where these parametrizations normalize their image, $\delta$ is upper semicontinuous \cite[Theorem~18]{GreuelPfister2023} and hence bounded by quasi-compactness. This bounds the $\delta$-invariant of each branch of a general plane projection of $(C,P)$ and of each union of two such branches. Formula~\eqref{eq:branches} then gives the quadratic bound, with $b(g)$ unspecified. Proposition~\ref{prop:local} gives the explicit coefficient $k_{\mathrm{loc}}(g)=14g^2-35g+22$.
\end{remark}

\subsection{The estimates of Noguchi–Winkelmann and Yamanoi}\label{sec:previous}
Noguchi and Winkelmann \cite[Thm.~1.1]{NoguchiWinkelmann2004} prove that there exists an integer $B(g,n,d)$ with the following property. Let $X$ be a smooth projective curve of genus $g$, let $A$ be a complex abelian variety of dimension $n$, and let $D$ be an effective ample divisor on $A$ with $D^n=d$. Every morphism $f\colon X\to A$ with $f(X)\not\subseteq D$ satisfies
\[
 \operatorname{ord}_x(f^*D)\le B(g,n,d) \qquad (x\in X).
\]
In our setting, let $f\colon X\to C\subset A$ be the normalization and let $P\in C\cap D$, with $C\not\subseteq D$. A local equation of $D$ at $P$ vanishes at $P$, so $m_x(f)\le \operatorname{ord}_x(f^*D)$ for every $x\in f^{-1}(P)$. Summing over the fibre gives
\[
 \mult_P(C)=\sum_{x\in f^{-1}(P)}m_x(f) \le r_P(C)\,B(g,n,d).
\]
Thus bounding the multiplicity of the image curve by this argument also requires a bound for the number of branches over $P$.

We retain the preceding notation and fix $(A,L)$. We deduce from Yamanoi \cite[Prop.~5]{Yamanoi2015} that for every $\eta>0$ there exists a constant $k_Y=k_Y(A,L,\eta)>0$ such that every reduced irreducible curve $C\subset A$ of geometric genus $g\ge2$ satisfies
\begin{equation}\label{eq:yamanoi}
 M(C)\le \eta N+k_Y(g-1), \qquad N=L\cdot C.
\end{equation}

Choose $P\in C$ with $\mult_P(C)=M(C)$. Translation by $-P$ preserves multiplicities and the numerical class of $L$, so we may assume $P=0$. Put $b=\#f^{-1}(0)$.

Choose $x_0\in X$. By Riemann--Roch, $h^0(X,\mathcal O_X((g+1)x_0))\ge2$, so there exists a nonconstant meromorphic function on $X$ with pole divisor bounded by $(g+1)x_0$. It defines a finite morphism $q\colon X\to\PP^1$ of degree $e\le g+1$. Choose the coordinate on $\PP^1$ so that $\infty\notin q(f^{-1}(0))$ and set
\[
 Y=q^{-1}(\CC),\qquad q_Y=q|_Y,\qquad f_Y=f|_Y.
\]
Then $f_Y^{-1}(0)=f^{-1}(0)$.

We apply \cite[Prop.~5, equation~(4.1)]{Yamanoi2015} with $S$ a point and $Z=\{0\}$. The exceptional alternative would imply that $f_Y(Y)\subseteq\Phi(B,\{0\})$ for some positive-dimensional abelian subvariety $B\subset A$. Here
\[
 \Phi(B,\{0\}) =\{a\in A:\dim((a+B)\cap\{0\})\ge\dim B-1\} =\begin{cases} B, & \dim B=1,\\
   \varnothing, & \dim B\ge2.
  \end{cases}
\]
Since $f_Y(Y)$ is dense in $C$, this would force $C=B$ with $\dim B=1$, contrary to $g\ge2$. Consequently, outside a set of radii of finite Lebesgue measure,
\begin{equation}\label{eq:yamanoi-counting}
 N^{(1)}(r,f_Y,\{0\}) \le \eta T(r,f_Y,L) +O_{A,L,\eta}\bigl(N_{\mathrm{ram}}(r,q_Y)\bigr)+O(1).
\end{equation}

With Yamanoi's normalization by $e$, the function $N^{(1)}$ counts each point of $f_Y^{-1}(0)$ once, and $N_{\mathrm{ram}}$ counts the ramification of $q_Y$ with multiplicity. Since $\#f_Y^{-1}(0)=b$ and $\deg f^*L=N$, the definitions and \cite[\S1.3, equations~(1.5)--(1.6)]{Yamanoi2015} give
\[
 \begin{aligned}
 \lim_{r\to\infty}\frac{N^{(1)}(r,f_Y,\{0\})}{\log r} &=\frac{b}{e},\\
 \lim_{r\to\infty}\frac{T(r,f_Y,L)}{\log r} &=\frac{N}{e},\\
 \lim_{r\to\infty}\frac{N_{\mathrm{ram}}(r,q_Y)}{\log r} &\le\frac{2g-2+2e}{e}.
 \end{aligned}
\]
The last inequality follows from Riemann--Hurwitz: the total ramification of $q$ is $2g-2+2e$, and $q_Y$ omits the fibre over $\infty$.

Dividing \eqref{eq:yamanoi-counting} by $\log r$, letting $r\to\infty$ outside the exceptional set, and multiplying by $e$ gives
\[
 b\le \eta N+O_{A,L,\eta}(2g-2+2e) =\eta N+O_{A,L,\eta}(g-1),
\]
where we used $e\le g+1$ and $g\ge2$. Lemma~\ref{lem:branchcount} now gives
\[
 M(C)=\mult_0(C)\le b+2g-2 \le \eta N+O_{A,L,\eta}(g-1),
\]
which proves \eqref{eq:yamanoi}.

\section{Polylogarithmic bounds in the degree}\label{sec:poly}

We prove Theorem~\ref{thm:A}. The main step is a multiplicity estimate uniform over all polarized targets. We pass by an isogeny to a principally polarized target and then apply restricted-Pfaffian point counting, using a height bound in reduced homology bases. Finally, Proposition~\ref{prop:local} transfers the estimate to the $\delta$-invariant.

\subsection{The Abel--Jacobi image in Betti coordinates}
Fix $g\ge2$. The Siegel upper half-space is
\[
 \mathfrak H_g =\{\tau=R+iY\in\operatorname{Mat}_{g\times g}(\CC) \mid \tau^t=\tau,\ Y>0\},
\]
where $R=\operatorname{Re}\tau$, $Y=\operatorname{Im}\tau$, and $Y>0$ means that $Y$ is positive definite.

Let $X$ be a smooth projective complex curve of genus $g$. Choose a symplectic basis $(a_1,\ldots,a_g,b_1,\ldots,b_g)$ of $H_1(X,\ZZ)$, so that $a_i\cdot a_j=b_i\cdot b_j=0$ and $a_i\cdot b_j=\delta_{ij}$. For $\eta\in H^0(X,K_X)$, the integral $\int_{a_j}\eta$ is its $j$-th $a$-period. The Riemann bilinear relations imply that a holomorphic differential whose $a$-periods all vanish is zero \cite[III.3.3]{FarkasKra1992}. Hence the linear map
\[
 H^0(X,K_X)\longrightarrow\CC^g,\qquad \eta\longmapsto\left(\int_{a_1}\eta,\ldots,\int_{a_g}\eta\right)
\]
is injective. Since $\dim H^0(X,K_X)=g$, it is an isomorphism. Let $\eta_1,\ldots,\eta_g$ be the inverse images of the standard basis vectors of $\CC^g$, so that $\int_{a_j}\eta_i=\delta_{ij}$. The matrix of $b$-periods
\begin{equation}\label{eq:normalized-period-matrix}
 \tau=\left(\int_{b_j}\eta_i\right)_{1\le i,j\le g}
\end{equation}
is called the \emph{normalized period matrix} of $X$ with respect to the chosen symplectic basis. The Riemann bilinear relations also imply that $\tau$ is symmetric and its imaginary part is positive definite, so $\tau\in\mathfrak H_g$ \cite[III.2.8]{FarkasKra1992}.

Every class $\gamma\in H_1(X,\ZZ)$ has a unique expression $\gamma=\sum_{j=1}^g(m_j a_j+n_j b_j)$ with $m_j,n_j\in\ZZ$. Writing $m$ and $n$ as column vectors, we obtain
\[
 \begin{pmatrix}
  \int_\gamma\eta_1\\ \vdots\\ \int_\gamma\eta_g
 \end{pmatrix}
 =m+\tau n.
\]
Since $m$ and $n$ range independently over $\ZZ^g$, these period vectors form the lattice $\Lambda_\tau:=\ZZ^g+\tau\ZZ^g$, called the \emph{period lattice of $X$} with respect to the normalized basis $\eta_1,\ldots,\eta_g$. 

Let $J_\tau:=\CC^g/\Lambda_\tau$ and let $\pi_\tau\colon\CC^g\to J_\tau$ be the quotient map. Fix $x_0\in X$. For a divisor $D=\sum_i n_i p_i$ of degree zero, the Abel--Jacobi isomorphism is given by
\[
 \begin{aligned}
 \Phi_\tau\colon J(X)=\Pic^0(X) &\xrightarrow{\ \sim\ } J_\tau,\\
 \OO_X(D) &\longmapsto \pi_\tau\left( \sum_i n_i\left(\int_{x_0}^{p_i}\eta_j\right)_{j=1}^g \right).
 \end{aligned}
\]
Changing the integration paths alters the sum by a period vector. Changing the base point leaves its class modulo $\Lambda_\tau$ unchanged because $\sum_i n_i=0$. Abel's theorem shows that the map descends to divisor classes and is injective, and Jacobi inversion gives surjectivity \cite[III.6.1--III.6.3 and III.6.6]{FarkasKra1992}.

In a symplectic basis, the integral automorphisms of $H_1(X,\ZZ)$ preserving the intersection pairing are represented by $\operatorname{Sp}_{2g}(\ZZ)$. This group acts on $\mathfrak H_g$ by
\[
 \sigma\cdot\tau=(a\tau+b)(c\tau+d)^{-1}, \qquad \sigma=\begin{pmatrix}a&b\\ c&d\end{pmatrix} \in\operatorname{Sp}_{2g}(\ZZ),
\]
where $a,b,c,d$ are $g\times g$ blocks. As the symplectic basis varies, the normalized period matrices defined by \eqref{eq:normalized-period-matrix} form a single orbit and thus determine a single point of the quotient $\operatorname{Sp}_{2g}(\ZZ)\backslash\mathfrak H_g$ \cite[\S3.2 and Fact~3.5]{PeterzilStarchenko2013}.

The \emph{Siegel fundamental set} $\mathcal F_g$ is the closed subset of $\mathfrak H_g$ consisting of the matrices $\tau=R+iY$ satisfying the following conditions \cite[Definitions~3.7 and~3.10 and Fact~3.11(a)]{PeterzilStarchenko2013}.

\begin{itemize}
 \item $Y$ is Minkowski reduced. Thus $Y_{k,k+1}\ge0$ for $1\le k<g$, and $v^tYv\ge Y_{kk}$ for every $1\le k\le g$ and every $v\in\ZZ^g$ with $\gcd(v_k,\ldots,v_g)=1$.

 \item $|R_{ij}|\le\tfrac12$ for all $1\le i,j\le g$.

 \item The determinant of the imaginary part is maximal at $\tau$ along its orbit, meaning that
 \[
  \det\bigl(\operatorname{Im}(\sigma\cdot\tau)\bigr)\le\det Y \qquad\text{for every }\sigma\in\operatorname{Sp}_{2g}(\ZZ).
 \]
\end{itemize}

Every orbit meets $\mathcal F_g$ \cite[Fact~3.12(a)]{PeterzilStarchenko2013}. We choose the symplectic basis so that its normalized period matrix $\tau$ lies in $\mathcal F_g$ and use the corresponding $\Phi_\tau$. For this choice we have
\begin{equation}\label{eq:siegel-reduction}
 \begin{gathered}
  Y\ge c_{\mathrm{red}}\operatorname{diag}(Y_{11},\ldots,Y_{gg}), \qquad Y_{11}\ge\sqrt{3}/2,\\
  Y_{ii}\le Y_{i+1,i+1}\quad(1\le i<g),\qquad |Y_{ij}|\le\tfrac12Y_{ii}\quad(1\le i<j\le g),
 \end{gathered}
\end{equation}
where $c_{\mathrm{red}}=c_{\mathrm{red}}(g)>0$ and the matrix inequality is in the sense of quadratic forms \cite[Facts~3.9(a)--(c) and~3.11(b)]{PeterzilStarchenko2013}.

Define the real-linear isomorphism
\[
 \iota_\tau\colon\RR^g\times\RR^g\longrightarrow\CC^g,\qquad (u,v)\longmapsto u+\tau v,
\]
where $u$ and $v$ are real column vectors, and put
\[
 B_g=[0,1[^g\times[0,1[^g,\qquad \Delta_\tau=\iota_\tau(B_g).
\]
The map $\iota_\tau$ sends $\ZZ^{2g}$ onto $\Lambda_\tau$. Since $B_g$ contains exactly one representative of each coset modulo $\ZZ^{2g}$, the restriction of $\pi_\tau\circ\iota_\tau$ to $B_g$ is a bijection onto $J_\tau$. Equivalently, $\Delta_\tau$ contains exactly one representative of each coset modulo $\Lambda_\tau$. Recall the Abel--Jacobi map
\[
 \alpha_{x_0}\colon X\longrightarrow J(X),\qquad x\longmapsto\OO_X(x-x_0),
\]
which sends $x$ to the isomorphism class of the line bundle associated with $x-x_0$. Since $g\ge2$, this map is injective \cite[III.6.4, Corollary~2]{FarkasKra1992}. Set
\begin{equation}\label{eq:AJcube}
 S_X=\{b\in B_g\mid (\pi_\tau\circ\iota_\tau)(b)\in\Phi_\tau(\alpha_{x_0}(X))\}.
\end{equation}
In other words $S_X\subseteq [0,1[^{2g}$ is precisely the set of Betti coordinates of the Abel-Jacobi image of $X$. For each $x\in X$, let $b_x$ be the unique point of $B_g$ satisfying
\[
 (\pi_\tau\circ\iota_\tau)(b_x)=\Phi_\tau(\alpha_{x_0}(x)).
\]
The assignment $x\mapsto b_x$ is a bijection from $X$ onto $S_X$.

In Section~\ref{sec:count} we count lattice points in linear images of
the set $S_X$ of Betti representatives defined in \eqref{eq:AJcube}.
We first cover the Abel--Jacobi curve by algebraic charts and estimate
the restricted Pfaffian complexity of a local lift on each chart.
To pass from a lift in $\CC^g$ to its representative in $B_g$, we
then bound the number of period translates of $\Delta_\tau$ met by the lift.
We use the format--degree filtration of Appendix~\ref{sec:pfaffian}.
 Let $\Psi_\tau\colon J_\tau\hookrightarrow\PP^{3^g-1}$ be the embedding associated with $3\Theta_\tau$ in the standard level-three theta coordinates, and put
\[
 i_X=\Psi_\tau\circ\Phi_\tau\circ\alpha_{x_0}.
\]
For a complex  disc $C=\{|t|<R\}$ write $C^{1/2}=\{|t|<2R\}$, and for a complex  annulus $C=\{r<|t|<R\}$ write $C^{1/2}=\{r/2<|t|<2R\}$.
\begin{lemma}\label{lem:AJ-charts}
There are discs or annuli $C_j\subseteq\CC$ and holomorphic maps
\begin{equation}\label{eq:thecover}
 \psi_j\colon C_j^{1/2}\longrightarrow i_X(X)\cap U_{a(j)} \quad (1\leq j\leq J),\qquad i_X(X)=\bigcup_{j=1}^{J}\psi_j(C_j),
\end{equation}
where $U_{a(j)}$ is a standard affine chart of $\PP^{3^g-1}$. One has $J\leq M(g)$, and each affine coordinate function $w$ of $\psi_j$ satisfies $P(t,w(t))=0$ on $C_j^{1/2}$ for some nonzero $P\in\CC[T,W]$ of total degree at most $D(g)$. In the sense of \S\ref{sec:A2}, the graph of each $\psi_j$ on $C_j^{1/2}$ admits a semialgebraic presentation of format $2\cdot 3^g$ and degree at most $K(g)$. All three bounds depend only on $g$.
\end{lemma}

\begin{proof}
By Poincar\'e's formula \cite[11.2.1]{BirkenhakeLange2004}, $\Theta_\tau$ has degree $g$ on the Abel--Jacobi curve. Thus $i_X(X)$ has degree $3g$ in $\PP^{3^g-1}$. Each nonempty standard affine piece has projective closure $i_X(X)$, so by \cite[Proposition~3]{Heintz1983} it can be cut out set-theoretically by at most $3^g$ polynomials, each of total degree at most $3g$.

In each such affine chart, apply the algebraic Cellular Parametrization Theorem \cite[Theorem~8]{BinyaminiNovikov2019} to these polynomials on the polydisc of radius $2$, enlarged to radius $4$, with the source enlargement chosen so that every enlarged one-dimensional cell contains $C_j^{1/2}$. The polydiscs of radius $2$ cover $\PP^{3^g-1}$, since a homogeneous coordinate of maximal modulus gives affine coordinates of modulus at most $1$. As in the proof of \cite[\S~4.1, Proposition~27]{BinyaminiNovikov2023}, retain the charts on which all the defining polynomials vanish identically. By compatibility these are exactly the charts whose image meets the curve, so their images on the cells $C_j$ cover the curve in each polydisc of radius $2$.

Each retained cell has dimension at most one, since cellular maps preserve dimension. On a punctured disc the affine coordinates are bounded by $4$, so the chart extends holomorphically across the puncture; the defining polynomials and the polynomial relations for the coordinate functions still vanish at the limiting point. A zero-dimensional cell contributes a single point, which we represent by a constant map on a disc. This gives \eqref{eq:thecover}.

For the fixed enlargements, Theorem~8 bounds the number of charts and their algebraic complexity in terms of the ambient dimension and the number and degrees of the defining polynomials. These quantities, as well as the number of affine charts, depend only on $g$. In one complex variable, the algebraic complexity of a coordinate function bounds the degree of the plane algebraic curve containing its graph \cite[\S~2.2.3]{BinyaminiNovikov2019}, hence the total degree of a polynomial relation in $(T,W)$. This gives the bounds $M(g)$ and $D(g)$.

Put $D=D(g)$. To bound the degree of a semialgebraic presentation of a coordinate graph, consider all polynomials of total degree at most $D$ at once. Write
\[
 P_c(T,W)=\sum_{\substack{a,b\geq 0\\a+b\leq D}}c_{ab}T^aW^b,\qquad c=(c_{ab})_{a+b\leq D}\in\CC^{\binom{D+2}{2}}.
\]
The parameter $c$ specifies the polynomial, and a second parameter $\rho$ specifies its domain $U_\rho$ in the $t$-plane. For discs, take $\rho=R>0$ and $U_\rho=\{|t|<R\}$. For annuli, take $\rho=(r,R)$ with $0<r<R$ and $U_\rho=\{r<|t|<R\}$. For each of the two domain types, consider the family
\[
 \mathcal E=\{(c,\rho,t,W)\mid t\in U_\rho,\ W\in\CC,\ P_c(t,W)=0\}.
\]
In real coordinates, $\mathcal E$ is defined by the inequalities on the radii and on $|t|^2$, together with the vanishing of the real and imaginary parts of $P_c(t,W)$. It is therefore semialgebraic. Choose a semialgebraic cell decomposition compatible with $\mathcal E$, ordering the real coordinates of $(c,\rho)$ first, then $\operatorname{Re}t,\operatorname{Im}t$, and finally $\operatorname{Re}W,\operatorname{Im}W$ \cite[Ch.~3, Theorem~(2.11)]{VandenDries1998}.

Fix an affine coordinate function $w$ of $\psi_j$. Choose $\rho$ so that $U_\rho=C_j^{1/2}$, and choose $c$ so that $P=P_c$ is an irreducible relation for $w$. Indeed, after factoring the relation already obtained, one factor vanishes identically on the graph of $w$ by the identity theorem, since $w$ is holomorphic and $U_\rho$ is connected. This factor has positive degree in $W$, since a nonzero polynomial in $T$ alone cannot vanish on $U_\rho$. Moreover, $P(t_0,W)$ is a nonzero polynomial for every $t_0\in U_\rho$. Otherwise $T-t_0$ would divide $P$, contrary to irreducibility and positive degree in $W$. Thus there are at most $D$ distinct roots above each $t_0$.

By \cite[Ch.~3, Proposition~(3.5)(ii)]{VandenDries1998}, the nonempty fibres of the cells at $(c,\rho)$ form a cell decomposition of $\CC\times\CC$ compatible with
\[
 \mathcal E_{c,\rho}=\{(t,W)\in U_\rho\times\CC\mid P(t,W)=0\}.
\]
Let $B'$ be a cell contained in $\mathcal E_{c,\rho}$. Writing $W=u+iv$, let $B_1$ and $B$ be its successive projections
\[
 B'\longrightarrow B_1\longrightarrow B,\qquad (t,u,v)\longmapsto(t,u)\longmapsto t.
\]
Both $B_1$ and $B$ are cells, and $B\subseteq U_\rho$. Above each $t\in B$, only finitely many values of $u$ can occur, since each is the real part of a root of $P(t,W)$. A band over $B$ would contain an interval of $u$-values above each $t$. Hence $B_1$ is the graph of a continuous semialgebraic function $u=a(t)$. Likewise, above each $(t,u)\in B_1$ only finitely many values of $v$ can occur, so $B'$ is the graph over $B_1$ of a continuous semialgebraic function $v=b(t,u)$. Thus, if $B$ has type $(i_1,i_2)$, then $B'$ has type $(i_1,i_2,0,0)$ and is the graph over $B$ of the function
\[
 t\longmapsto a(t)+i\,b(t,a(t)).
\]

Applying this argument to all the cells of $\mathcal E_{c,\rho}$ projecting onto the same $B$ gives continuous semialgebraic functions $s_1,\ldots,s_k\colon B\to\CC$. Their graphs are disjoint and together contain all the roots above $B$. Since $P(t,w(t))=0$, the sets
\[
 E_i=\{t\in B\mid w(t)=s_i(t)\},\qquad 1\leq i\leq k,
\]
form a disjoint cover of $B$. Each $E_i$ is closed in $B$ by continuity, and its complement is closed as the finite union of the other $E_h$. Since $B$ is connected, exactly one $E_i$ equals $B$. Thus the graph of $w$ over $B$ is one whole cell of the specialized decomposition. These base cells cover $U_\rho$, since $(t,w(t))\in\mathcal E_{c,\rho}$ for every $t\in U_\rho$.

For fixed $D$ and each domain type, choose a quantifier-free semialgebraic formula for each cell of the original decomposition. The graph of $w$ is defined by the disjunction of the selected cell formulas after substitution of $(c,\rho)$. Substitution cannot increase the total degree of any polynomial. Consequently, the sum of the presentation degrees of all the original cell formulas, counting atomic occurrences as in \S\ref{sec:A2}, bounds the degree of this disjunction. Let $K_0(D)$ be the larger of the sums obtained for discs and for annuli. This bound is uniform in the coefficients, the radii and the choice of $w$.

Finally, the graph of $\psi_j$ is defined by the conjunction of the formulas for its $3^g-1$ affine coordinates. Its presentation therefore has degree at most $K(g)=(3^g-1)K_0(D(g))$ and format $2\cdot 3^g$, the real dimension of $\CC\times\CC^{3^g-1}$.
\end{proof}

Fix the cover obtained in Lemma~\ref{lem:AJ-charts}. Keep each disc $C_j$, and cover each annulus $C_j$ by the three simply connected sectors
\[
 C_j\cap\{t\in\CC\mid \operatorname{Re}(e^{-2\pi i k/3}t)>0\},\qquad k=0,1,2.
\]
Denote the resulting domains by $D_j$ and the restricted maps again by $\psi_j$. Their images cover $i_X(X)$, and there are at most $3M(g)$ of them. Restricting from $C_j^{1/2}$ to $D_j$ adds only the radial inequalities defining $C_j$ and, for a sector, one linear inequality. The restricted chart graphs therefore retain semialgebraic presentations of degree bounded solely in terms of $g$.

\begin{lemma}\label{lem:AJ-local-lifts}
For each $j$, let $\widetilde u_j\colon D_j\to\CC^g$ be any holomorphic lift of $\Psi_\tau^{-1}\circ\psi_j$ through $\pi_\tau$. There exist positive integers $\mathfrak f_0(g)$ and $\mathfrak d_0(g)$, depending only on $g$, such that
\[
 \operatorname{graph}(\widetilde u_j)\in\Omega_{\mathfrak f_0(g),\mathfrak d_0(g)}
\]
for every $j$ and every choice of lift.
\end{lemma}


\begin{proof}
Let $\boldsymbol\eta$ be the column of holomorphic differentials $\eta_1,\ldots,\eta_g$ on $X$ normalized by $\int_{a_\ell}\eta_k=\delta_{k\ell}$ for the chosen symplectic basis. Put $K_j=\overline{D_j}$. If $D_j$ is a disc, take $V_j=C_j^{1/2}$. If $D_j=C_j\cap\{\operatorname{Re}(e^{-i\theta}t)>0\}$ is an annular sector, take $V_j=C_j^{1/2}\setminus\{-s e^{i\theta}\mid s\ge0\}$. In either case $V_j$ is a simply connected open neighbourhood of $K_j$ on which $\chi_j=i_X^{-1}\circ\psi_j$ is holomorphic. Fix $t_j\in D_j$. The unique primitive of $\chi_j^*\boldsymbol\eta$ on $V_j$ with value $\widetilde u_j(t_j)$ at $t_j$ is
\[
 F_j(t)=\widetilde u_j(t_j)+\int_{t_j}^{t}\chi_j^*\boldsymbol\eta,
\]
where the integral is taken componentwise along any path in $V_j$. For $t\in D_j$, the Abel--Jacobi integral formula gives
\[
 \pi_\tau\!\left(\int_{t_j}^{t}\chi_j^*\boldsymbol\eta\right)
 =\Phi_\tau\!\left(\OO_X\bigl(\chi_j(t)-\chi_j(t_j)\bigr)\right)
 =\pi_\tau\bigl(\widetilde u_j(t)-\widetilde u_j(t_j)\bigr).
\]
Thus $F_j-\widetilde u_j$ is continuous on $D_j$, takes values in $\Lambda_\tau$, and vanishes at $t_j$. Since $D_j$ is connected and $\Lambda_\tau$ is discrete,
\begin{equation}\label{eq:AJ-local-integral}
 \widetilde u_j(t)=F_j(t)=\widetilde u_j(t_j)+\int_{t_j}^{t}\chi_j^*\boldsymbol\eta,\qquad t\in D_j.
\end{equation}
Binyamini and Novikov sketch the proof of the uniform restricted Pfaffian bound for local Abel--Jacobi lifts in \cite[\S~4.1, proof of Proposition~27, paragraph containing~(4.3)]{BinyaminiNovikov2023}. In Appendix~\ref{app:AJ-chart-bound} we give a complete proof for the filtration of \S\ref{sec:A2}, showing that the format and degree of $\operatorname{graph}(F_j|_{K_j})$ are bounded in terms of $g$ alone.

Write $t=x+iy$, $F_{j,k}=u_k+iv_k$ and $\chi_j^*\eta_k=(p_k+ir_k)\,dt$. Then
\[
 du_k=p_k\,dx-r_k\,dy,\qquad dv_k=r_k\,dx+p_k\,dy.
\]
Once $x,y,p_k,r_k$ belong to a bounded Pfaffian chain in local parameters, these identities allow $u_k,v_k$ to be appended to the chain, independently of their additive constants. Lemma~\ref{lem:AJ-chart-compact-graph} uses the parameter $t$ away from the exceptional values and a local coordinate on $X$ at those values. It gives bounds depending only on $g$ for the format and degree of $\operatorname{graph}(F_j|_{K_j})$.

By \eqref{eq:AJ-local-integral},
\[
 \operatorname{graph}(\widetilde u_j)=\operatorname{graph}(F_j|_{K_j})\cap(D_j\times\CC^g).
\]
The disc or sector $D_j$ is defined by at most two quadratic radial inequalities and one linear inequality. Proposition~\ref{prop:pfaffian-semialgebraic-operations}(i) therefore gives the asserted bound.
\end{proof}

The next lemma shows that the number of lattice translates of the fundamental parallelepiped $\Delta_\tau$ met by each lifted region $\widetilde u_j(D_j)$ is bounded solely in terms of $g$.

\begin{lemma}\label{lem:AJ-period-translates}
There exists $N(g)$ such that, for every $j$ and every lift $\widetilde u_j$ from Lemma~\ref{lem:AJ-local-lifts}, the set
\[
 L_j=\{\lambda\in\Lambda_\tau\mid \widetilde u_j(D_j)\cap(\Delta_\tau+\lambda)\ne\varnothing\}
\]
has at most $N(g)$ elements.
\end{lemma}

\begin{proof}
Consider the map
\[
 H\colon\mathcal F_g\times B_g\longrightarrow\PP^{3^g-1}(\CC),\qquad (\tau,b)\longmapsto\Psi_\tau\bigl(\pi_\tau(\iota_\tau(b))\bigr).
\]
We first prove that $H$ is jointly definable in $\RR_{\mathrm{an},\exp}$. Put $D=3I_g$. For $b=(x,y)\in B_g$, write
\[
 \sigma=3\tau,\qquad z=3\iota_\tau(b)=3x+\sigma y.
\]
Multiplication by $3$ sends $\Lambda_\tau$ onto $D\ZZ^g+\sigma\ZZ^g$. Thus, in the standard level-three theta coordinates of \cite[\S~4.2, Remark~4.2 and Fact~4.3]{PeterzilStarchenko2013}, we have
\[
 H(\tau,b)=\varphi^D(z,\sigma)
 =\left[\vartheta\!\left[\begin{smallmatrix}c\\0\end{smallmatrix}\right](z,\sigma)\right]_{c\in{\{0,\,1/3,\,2/3\}}^g}.
\]

We check the hypotheses of \cite[Notation~6.2 and Theorem~6.5]{PeterzilStarchenko2013}. Put $Y=\operatorname{Im}\sigma=3\operatorname{Im}\tau$. Since $\tau\in\mathcal F_g$, the matrix $Y$ is Minkowski reduced and $Y_{11}\ge 3\sqrt{3}/2$. By \eqref{eq:siegel-reduction}, $|Y_{ik}|\le Y_{ii}$ for all $i,k$. Since $x,y\in[0,1)^g$ and $|\operatorname{Re}\tau_{ik}|\le 1/2$, we obtain
\[
 |\operatorname{Im}z_i|\le\sum_{k=1}^g|Y_{ik}|\le gY_{ii},\qquad
 |\operatorname{Re}\sigma_{ik}|\le\tfrac32,\qquad
 |\operatorname{Re}z_i|\le 3+\tfrac{3g}{2}.
\]
Hence $(z,\sigma)$ belongs to the truncated tube of Theorem~6.5 with $m=g$, $d=1$ and $R=3+3g/2$. On this tube each of the displayed theta functions is definable in $\RR_{\mathrm{an},\exp}$.%
\footnote{For the unshifted tube in the proof of \cite[Proposition~6.4]{PeterzilStarchenko2013}, take an integer cone parameter $m$ and cutoffs $0<d_0<d_1$. Proposition~6.3 gives boundedness of the auxiliary periodic function $\theta$ on the tube over $C_m-v$ with $\ell_{1,1}>d_0$, where $v=(0,\beta^*)\in\operatorname{int}(C_m)$. In its Gaussian estimate, retaining $\operatorname{Im}\tau_{gg}=\beta_{gg}-\beta^*_{gg}$ introduces the fixed factor $e^{2\pi k\beta^*_{gg}}$ in the upper bound. By Claim~5.2 and Remark~5.3, write $C_m=Q(\RR_{\ge0}^s)$ with $Q$ integral and choose $v'\in\RR_{>0}^s$ with $Qv'=v$. Apply the positive-orthant case of Theorem~5.8 to $\theta\circ Q_{\CC}$ with shift $u'=0$ and cutoff $d_1$. The coefficients of $\ell_{1,1}\circ Q$ are nonnegative; zero coefficients simply omit factors from the monomial in that proof, and the coordinate bounds still give compactness. Projecting by $Q_{\CC}$ gives definability on the unshifted tube over $C_m$ with $\ell_{1,1}\ge d_1$ and bounded real parts: a fixed real linear right inverse of $Q$ gives bounded lifts of the real parts. The rescaling in Proposition~6.4 and the characteristic shift in Theorem~6.5 then give the asserted restriction.}
The theta coordinates have no common zero by Fact~4.3(a) of the same paper. The set $\mathcal F_g$ is semialgebraic by \cite[Fact~3.11(c)]{PeterzilStarchenko2013}, and $(\tau,x,y)\mapsto(3x+3\tau y,3\tau)$ is semialgebraic. It follows that $H$ is jointly definable in $\RR_{\mathrm{an},\exp}$.

For fixed $\tau$, the map $H(\tau,\cdot)$ sends $B_g$ bijectively onto $\Psi_\tau(J_\tau)$. Indeed, $\iota_\tau$ identifies $B_g$ with the half-open parallelepiped $\Delta_\tau$, which contains exactly one representative of each coset of $\Lambda_\tau$, and $\Psi_\tau$ is injective. Thus each chart $\psi_j$ determines a map $r_j\colon D_j\to B_g$ by the condition
\[
 H(\tau,r_j(t))=\psi_j(t).
\]

For fixed $g$, the proof of Lemma~\ref{lem:AJ-charts} gives a finite list of semialgebraic formulas for the chart graphs. For each affine coordinate we selected a subset of a fixed finite collection of cells, took the conjunction over the $3^g-1$ coordinates, and imposed the inequalities defining the disc or annular sector. Denote the resulting formulas by $\Phi_\alpha(p,t,w)$, where
\[
 p\in\RR^{q_\alpha},\qquad t\in\CC,\qquad w\in\PP^{3^g-1}(\CC).
\]
Here $p$ records the real and imaginary parts of the polynomial coefficients and the radii of the domain. Each formula uses the coordinates of $w$ in a specified standard affine chart. For every $j$, there are an index $\alpha$ and a parameter $p_j$ such that
\[
 \Phi_\alpha(p_j,t,w)\quad\Longleftrightarrow\quad (t,w)\in\operatorname{graph}(\psi_j).
\]

For each $\alpha$, define
\[
 \mathcal R_\alpha=\bigl\{(\tau,p,t,b)\in\mathcal F_g\times\RR^{q_\alpha}\times\CC\times B_g\mid\Phi_\alpha(p,t,H(\tau,b))\bigr\}.
\]
This relation is definable in $\RR_{\mathrm{an},\exp}$. Fix $j$ and the corresponding $\tau,\alpha,p_j$. For $(t,b)\in\CC\times B_g$, we have
\[
\begin{aligned}
 (t,b)\in(\mathcal R_\alpha)_{\tau,p_j}
 &\quad\Longleftrightarrow\quad \Phi_\alpha(p_j,t,H(\tau,b))\\
 &\quad\Longleftrightarrow\quad t\in D_j\ \text{and}\ H(\tau,b)=\psi_j(t)\\
 &\quad\Longleftrightarrow\quad t\in D_j\ \text{and}\ b=r_j(t).
\end{aligned}
\]
The second equivalence follows from the choice of $p_j$, and the third from the uniqueness of $r_j(t)$. Hence $(\mathcal R_\alpha)_{\tau,p_j}=\operatorname{graph}(r_j)$.

For each $\alpha$, choose a cell decomposition $\mathcal D_\alpha$ compatible with $\mathcal R_\alpha$, ordering the real coordinates of $(\tau,p)$ first, then $\operatorname{Re}t,\operatorname{Im}t$, and finally the coordinates of $b$ \cite[Ch.~3, Theorem~(2.11)]{VandenDries1998}. Put $N(g)=\max_\alpha\#\mathcal D_\alpha$. By \cite[Ch.~3, Proposition~(3.5)(ii)]{VandenDries1998}, the nonempty fibres of these cells at $(\tau,p_j)$ form a cell decomposition compatible with $\operatorname{graph}(r_j)$.

Let $\Gamma$ be a cell of this decomposition contained in $\operatorname{graph}(r_j)$, and let $B$ be its projection onto the $t$-plane. Then $B$ is a cell. For each $t\in B$, the unique point of $\Gamma$ above $t$ is $(t,r_j(t))$. Thus
\[
 \Gamma=\{(t,r_j(t))\mid t\in B\}.
\]
Distinct graph cells therefore have disjoint projections, and their projections partition $D_j$ into at most $N(g)$ connected cells.

To see that $r_j$ is continuous on $B$, write $r_j(t)=(b_1(t),\ldots,b_{2g}(t))$. Put $\Gamma_0=B$, and let $\Gamma_k$ be the projection of $\Gamma$ onto $(t,b_1,\ldots,b_k)$. Above each point of $\Gamma_{k-1}$ the fibre of $\Gamma_k$ is a singleton. By the definition of a cell, $\Gamma_k$ is the graph of a continuous function $h_k\colon\Gamma_{k-1}\to\RR$. Hence $b_1(t)=h_1(t)$ and
\[
 b_k(t)=h_k\bigl(t,b_1(t),\ldots,b_{k-1}(t)\bigr)\qquad(2\le k\le 2g).
\]
Induction gives continuity of $r_j$ on $B$.

For $t\in D_j$, put $\lambda_j(t)=\widetilde u_j(t)-\iota_\tau(r_j(t))$. By the lifting property of $\widetilde u_j$ and the defining equation for $r_j$,
\[
 \Psi_\tau\bigl(\pi_\tau(\widetilde u_j(t))\bigr)
 =\psi_j(t)=H(\tau,r_j(t))
 =\Psi_\tau\bigl(\pi_\tau(\iota_\tau(r_j(t)))\bigr).
\]
Since $\Psi_\tau$ is injective, $\lambda_j(t)\in\ker\pi_\tau=\Lambda_\tau$. On each connected cell $B$ of the partition, $\lambda_j$ is continuous and hence constant because $\Lambda_\tau$ is discrete. Finally, $\iota_\tau(r_j(t))\in\Delta_\tau$, so the unique translate containing $\widetilde u_j(t)$ is $\Delta_\tau+\lambda_j(t)$. Thus $L_j=\lambda_j(D_j)$ and $\#L_j\le N(g)$.
\end{proof}

\begin{proposition}\label{lem:AJcomplexity}
For each $g\geq2$ there exist positive integers $\mathfrak f(g)$ and
$\mathfrak d(g)$ such that
\[
                     S_X\in\Omega_{\mathfrak f(g),\mathfrak d(g)}
\]
for every smooth projective connected complex curve $X$ of genus
$g$, every $x_0\in X$, and every symplectic basis of $H_1(X,\ZZ)$
whose normalized period matrix lies in $\mathcal F_g$.
\end{proposition}

\begin{proof}
For each $j$ and $\lambda\in L_j$, put
\[
 S_{j,\lambda}=
 \{b\in B_g\mid \widetilde u_j(t)=\iota_\tau(b)+\lambda
                          \text{ for some }t\in D_j\}.
\]
For fixed $j$ the union of these sets over $\lambda\in L_j$
is $r_j(D_j)$, by uniqueness of the representative in $B_g$.
The chart images cover $i_X(X)$, so
\[
                         S_X=\bigcup_j\bigcup_{\lambda\in L_j}S_{j,\lambda}.
\]
Each $S_{j,\lambda}$ is the image of
$\operatorname{graph}(\widetilde u_j)$ under the semialgebraic
relation $b\in B_g$, $z=\iota_\tau(b)+\lambda$, with input $(t,z)$
and output $b$. Its coefficients depend on $\tau$ and $\lambda$.
By Lemma~\ref{lem:AJ-local-lifts} and
Proposition~\ref{prop:pfaffian-semialgebraic-operations}(i), all
these sets belong to a common
$\Omega_{\mathfrak f_1(g),\mathfrak d_1(g)}$. There are at most
$3M(g)N(g)$ terms by Lemmas~\ref{lem:AJ-charts}
and~\ref{lem:AJ-period-translates}. Proposition~\ref{prop:pfaffian-unions-components}(i)
therefore gives
\[
 S_X\in\Omega_{\mathfrak f_1(g),\,3M(g)N(g)\mathfrak d_1(g)} .
 \qedhere
\]
\end{proof}

\subsection{Counting lattice values and bounding local multiplicities}
\label{sec:count}

Throughout this subsection, let $(A,L)$ be a polarized complex abelian variety, let $C\subset A$ be a reduced irreducible curve, and let $f\colon X\to C\subset A$ be its normalization. Assume that $X$ has genus $g\ge 2$. Fix $P\in C$ and choose $x_0\in f^{-1}(P)$ as the base point of the Abel--Jacobi map. Choose a symplectic basis of $H_1(X,\ZZ)$ whose normalized period matrix lies in $\mathcal F_g$, and write $b_x\in S_X$ for the Betti representative of $\alpha_{x_0}(x)$. Our aim is to bound $\#f^{-1}(P)$, the number of branches of $C$ at $P$.

Proposition~\ref{lem:AJcomplexity} bounds the format and degree of $S_X$ in terms of $g$. For $x\in f^{-1}(P)$, however, $b_x$ need not be rational. We therefore translate $P$ to the origin and pass to a principally polarized quotient $B'$ of dimension $r$. In symplectic homology bases, the induced homomorphism $J(X)\to B'$ is represented by an integral matrix $Q$ such that $Qb_x\in\ZZ^{2r}$ for every $x\in f^{-1}(P)$. Put $S_Q:=Q(S_X)\subseteq\RR^{2r}$. We show that $S_Q$ has empty algebraic part and bound the heights of these lattice points in terms of $L\cdot C$. The counting theorem then bounds the number of distinct values $Qb_x$. To obtain the branch bound, we also bound, in terms of $g$ alone, the number of points of $f^{-1}(P)$ giving each value.

Put $N=L\cdot C$ and $C_0=C-P$, and let $B\subseteq A$ be the abelian subvariety generated by $C_0$. Writing $t_P$ for translation by $P$, set $L_B=(t_P^*L)|_B$, so that $L_B\cdot C_0=N$. Since $f(x_0)=P$, the map $x\mapsto f(x)-P$ induces a homomorphism $J(X)\to B$. Its image contains $C_0$, so it is surjective and $r:=\dim B\le g$. If $r=1$, then $C_0=B$ would be an elliptic curve, contrary to $g\ge2$. Thus $2\le r\le g$.

By polarization descent \cite[Proposition~2.1 and the preceding discussion]{DolgachevLehavi2008}, there are a principally polarized abelian variety $(B',\Theta)$ and an isogeny $\pi\colon B\to B'$ such that $\pi^*\Theta\simeq L_B$. Since $f(x)-P$ lies in $C_0\subseteq B$ for every $x\in X$, we may define the morphism
\[
 u\colon X\longrightarrow B',\qquad x\longmapsto\pi(f(x)-P).
\]
Put $C'=u(X)\subseteq B'$. Since $C'$ contains $0$ and generates $B'$, and $\dim B'=r\ge2$, it cannot be a translate of an elliptic curve. Moreover,
\begin{equation}\label{eq:principalizedfibre}
 f^{-1}(P)\subseteq u^{-1}(0),\qquad \deg u^*\Theta=N.
\end{equation}
Indeed, $u(x)=0$ whenever $f(x)=P$, and $u^*\Theta\simeq f^*L$ has degree $L\cdot C$ because $f$ is the normalization of $C$.

\begin{lemma}\label{lem:matrixheight}
In the setting above, let $\phi\colon J(X)\to B'$ be the homomorphism induced by $u\colon X\to B'$, so that $u=\phi\circ\alpha_{x_0}$. In reduced symplectic homology bases on $J(X)$ and $B'$, the integral matrix
\[
 Q=\phi_\ast\colon H_1(J(X),\mathbb Z)\to H_1(B',\mathbb Z)
\]
satisfies
\[
 \|Q\|_\infty\ll_{g,r}N,
\]
where $r=\dim B'$, $N=L\cdot C$, and $\|Q\|_\infty$ is the maximum of the absolute values of the entries of $Q$.
\end{lemma}

\begin{proof}
Write $J=J(X)$ and let $\Theta_J$ be its principal polarization. Since both polarizations are principal, the polarized adjoint
\[
 \phi^\dagger=\lambda_{\Theta_J}^{-1}\phi^\vee\lambda_\Theta\colon B'\to J
\]
is a homomorphism. On complex tangent spaces, $\phi^\dagger$ is the Hermitian adjoint of $\phi$ for the polarization metrics \cite[Proposition~5.1.1]{BirkenhakeLange2004}. Thus $S=\phi^\dagger\phi$ is positive semidefinite. By \eqref{eq:principalizedfibre} and Poincar\'e's formula \cite[11.2.1]{BirkenhakeLange2004},
\[
 N=\deg u^*\Theta=\int_J c_1(\phi^*\Theta)\frac{c_1(\Theta_J)^{g-1}}{(g-1)!}
 =\operatorname{tr}_{\CC}(S).
\]
The last equality follows by evaluating the invariant forms in a unitary frame diagonalizing $S$ and using $\int_J c_1(\Theta_J)^g/g!=1$.

Put
\[
 E_m=\begin{pmatrix}0&I_m\\-I_m&0\end{pmatrix}.
\]
The homology matrix of $\phi^\dagger$ is $Q^\dagger=E_g^{-1}Q^tE_r$. Hence
\[
 M=\begin{pmatrix}0&-Q^\dagger\\ Q&0\end{pmatrix}
\]
is an integral endomorphism of the homology lattice of $J\times B'$. For the product polarization metric, $M$ is skew-adjoint. Its squared operator norm is the largest eigenvalue of $S$, so $\|M\|_{\mathrm{op}}\le\sqrt N$. We now bound the entries of $M$ in the chosen reduced bases.

Consider one factor of dimension $m$, with reduced period matrix $\tau=R+iY$. Write $Y=La^2L^t$, where $L$ is lower unitriangular and $a=\operatorname{diag}(a_1,\ldots,a_m)$ has positive entries. Since $Y$ is Minkowski reduced, \cite[Theorem~3.16 and Lemma~3.17]{SchulzePillot2020} gives $a_i^2\asymp_m Y_{ii}$ and bounds the entries of $L$ in terms of $m$. Since $L$ is unitriangular, the entries of $L^{-1}$ are bounded in terms of $m$ as well. In the period basis $(I_m,\tau)$, a real homology vector $(x,y)$ represents $x+\tau y$. Its squared polarization norm is
\[
 (x+Ry)^tY^{-1}(x+Ry)+y^tYy
 =\|a^{-1}L^{-1}(x+Ry)\|_2^2+\|aL^ty\|_2^2.
\]
Thus the norm of $z=\binom{x}{y}$ is $\|DUz\|_2$, where
\[
 D=\operatorname{diag}(a^{-1},a),\qquad
 U=\begin{pmatrix}L^{-1}&L^{-1}R\\0&L^t\end{pmatrix}.
\]
Order the coordinates as $x_m,\ldots,x_1,y_1,\ldots,y_m$, permuting rows and columns accordingly. In this order $U$ is upper unitriangular, and the entries of $U$ and $U^{-1}$ are bounded in terms of $m$, since $|R_{ij}|\le\tfrac12$ for $\tau\in\mathcal F_m$. The diagonal of $D$ is $(a_m^{-1},\ldots,a_1^{-1},a_1,\ldots,a_m)$. Put $b_i=\max\{1,\sqrt{Y_{ii}}\}$. Since $Y_{11}\ge\sqrt{3}/2$ and the diagonal entries of $Y$ are nondecreasing, $b_i\asymp_m a_i$ and
\[
 b_m^{-1}\le\cdots\le b_1^{-1}\le b_1\le\cdots\le b_m.
\]

For the product $J\times B'$, merge the two ordered lists of $b$-weights, preserving the order within each factor, and permute the coordinates accordingly. Write $s_1\le\cdots\le s_d$ for the resulting list, where $d=2(g+r)$. The product norm still has the form $\|DUz\|_2$, with $D=\operatorname{diag}(d_1,\ldots,d_d)$ and $d_i\asymp_{g,r}s_i$. The matrices $U$ and $U^{-1}$ remain upper unitriangular with entries bounded in terms of $g,r$. The permutation preserves integrality and the maximum absolute entry of $M$.

Write $W=UMU^{-1}$ and $K=DWD^{-1}$. Since $DU$ is an isometry from the product polarization metric to the Euclidean metric, $K$ is skew-symmetric and $\|K\|_{\mathrm{op}}\le\sqrt N$. It follows that
\[
 |W_{ij}|=\frac{d_j}{d_i}|K_{ij}|
 \ll_{g,r}\sqrt N\,\frac{s_j}{s_i}.
\]
In the $(i,j)$ entry of $M=U^{-1}WU$, only entries $W_{k\ell}$ with $k\ge i$ and $\ell\le j$ occur. For these indices $s_\ell/s_k\le s_j/s_i$. Since $U$ and $U^{-1}$ have bounded entries, there is a constant $c=c(g,r)\ge1$ such that
\[
 |M_{ij}|\le c\sqrt N\,\frac{s_j}{s_i}\qquad(1\le i,j\le d).
\]

Suppose that $s_j>c\sqrt N\,s_i$. For every $k\ge j$ and $\ell\le i$, we then have
\[
 |M_{k\ell}|\le c\sqrt N\,\frac{s_\ell}{s_k}
 \le c\sqrt N\,\frac{s_i}{s_j}<1.
\]
Integrality gives $M_{k\ell}=0$ for all such $k,\ell$. By upper triangularity, these are the only entries of $M$ that contribute to $W_{ji}=(UMU^{-1})_{ji}$, so $W_{ji}=0$. Since $K=DWD^{-1}$ and $D$ is diagonal, $K_{ji}=0$. Skew-symmetry gives $K_{ij}=0$, and hence $W_{ij}=0$ as well.

Thus every nonzero entry $W_{ij}$ satisfies $s_j/s_i\le c\sqrt N$. Substitution into the bound for $W_{ij}$ gives $\|W\|_\infty\ll_{g,r}N$. Conjugating back by $U$ gives $\|M\|_\infty\ll_{g,r}N$. Since $Q$ is a block of $M$ in the original ordering, we conclude that $\|Q\|_\infty\ll_{g,r}N$, as required.
\end{proof}

\noindent\emph{Sharpness of the matrix bound.}
Fix $X$ of genus $g\ge2$ and a reduced period matrix $\tau$ for $J(X)$. For each integer $m\ge1$, let $\Theta_m$ be the standard principal polarization on $J_{m\tau}$ and consider the isogeny
\[
 \phi_m\colon J_\tau\longrightarrow J_{m\tau},\qquad
 [z]\longmapsto[mz].
\]
In the period bases $(I_g,\tau)$ and $(I_g,m\tau)$, its homology matrix is $\operatorname{diag}(mI_g,I_g)$. Thus $\phi_m^*\Theta_m\equiv m\Theta_J$, since the pullback multiplies the alternating form of the principal polarization by $m$. Moreover, the image of the first source basis vector is a nonzero element of $mH_1(J_{m\tau},\ZZ)$. Its coordinates in any integral basis of the target are therefore all divisible by $m$. In particular, the matrix $Q_m$ in any reduced target basis satisfies $\|Q_m\|_\infty\ge m$.

Let $C_m=\phi_m(\alpha_{x_0}(X))$ with its reduced structure, and let $Y_m$ be its normalization. Since $C_m$ contains $0$ and generates $J_{m\tau}$, the induced homomorphism $J(Y_m)\to J_{m\tau}$ is surjective. Hence $g(Y_m)\ge g$. Riemann--Hurwitz for $X\to Y_m$ gives
\[
 g-1\ge\deg(X\to Y_m)\bigl(g(Y_m)-1\bigr),
\]
so $\deg(X\to Y_m)=1$. By Poincar\'e's formula \cite[11.2.1]{BirkenhakeLange2004}, $\deg\alpha_{x_0}^*\Theta_J=g$. Consequently
\[
 N_m:=\Theta_m\cdot C_m=\deg\alpha_{x_0}^*\phi_m^*\Theta_m=mg,
 \qquad \|Q_m\|_\infty\ge N_m/g.
\]
Thus the linear dependence on $N$ is optimal already for $r=g$ and a fixed normalization $X$.

Choose reduced period matrices $\tau$ and $\sigma$ for $J(X)$ and $B'$, respectively, and let $p_\tau\colon\CC^g\to J(X)$ and $p_\sigma\colon\CC^r\to B'$ be the corresponding quotient maps. Let $F\colon\CC^g\to\CC^r$ be the complex linear lift of $\phi$, and let $Q$ be the matrix of $\phi_*$ in the corresponding homology bases. Extending $Q$ by real linearity and using $u=\phi\circ\alpha_{x_0}$, we obtain the commutative diagram
\[
\begin{tikzcd}[row sep=large, column sep=huge]
\RR^{2g} \arrow[r,"Q"] \arrow[d,"\iota_\tau"'] & \RR^{2r} \arrow[d,"\iota_\sigma"] \\
\CC^g \arrow[r,"F"] \arrow[d,"p_\tau"'] & \CC^r \arrow[d,"p_\sigma"] \\
J(X) \arrow[r,"\phi"] & B' \\
X \arrow[u,"\alpha_{x_0}"] \arrow[ur,"u"']
\end{tikzcd}
\]
For $x\in X$, let $b_x\in S_X$ be the unique Betti representative of $\alpha_{x_0}(x)$, so that $p_\tau(\iota_\tau(b_x))=\alpha_{x_0}(x)$. Following the diagram from $b_x$ to $B'$ gives $u(x)=p_\sigma(\iota_\sigma(Qb_x))$. Since $\ker p_\sigma=\iota_\sigma(\ZZ^{2r})$, we obtain
\begin{equation}\label{eq:latticevaluecriterion}
 u(x)=0\quad\Longleftrightarrow\quad Qb_x\in\ZZ^{2r}.
\end{equation}
Thus each lattice value $q\in S_Q\cap\ZZ^{2r}$ contributes exactly $\#\{b\in S_X\mid Qb=q\}$ points to $u^{-1}(0)$.

\begin{lemma}\label{lem:algpart}
The set $S_Q$ has empty algebraic part.
\end{lemma}

\begin{proof}
A connected positive-dimensional semialgebraic subset of $S_Q$ would contain a nonconstant continuous semialgebraic arc $\beta:[0,1]\to S_Q$, real analytic on $]0,1[$. The same holds for $\iota_\sigma\circ\beta$ since $\iota_\sigma$ is a real linear isomorphism. Since $S_Q=Q(S_X)$ and $p_\sigma(\iota_\sigma(Qb_x))=u(x)$, its exponential image lies in $C'$. This image is infinite since the exponential has discrete fibres. By the abelian Ax--Lindemann theorem \cite[Theorem~5.4]{HabeggerPila2016}, its Zariski closure is a translate of an abelian subvariety. This closure must equal the irreducible curve $C'$. Since $0\in C'$, this would make $C'$ an elliptic subvariety of $B'$, contradicting the fact that $C'$ generates $B'$ and $\dim B'\ge2$.
\end{proof}

\begin{lemma}\label{lem:latticefibres}
Let $Q$ be the matrix associated with $u$. There exist $\mathfrak f=\mathfrak f(g,r)$ and $\mathfrak d=\mathfrak d(g,r)$ such that $S_Q$ belongs to $\Omega_{\mathfrak f,\mathfrak d}$. Moreover,
\[
 \#\{b\in S_X\mid Qb=w\}\ll_{g,r}1
 \qquad(w\in\RR^{2r}).
\]
\end{lemma}

\begin{proof}
By Proposition~\ref{lem:AJcomplexity}, $S_X$ has format and degree bounded in terms of $g$. Proposition~\ref{prop:pfaffian-semialgebraic-operations}(ii), applied to $Q\colon\RR^{2g}\to\RR^{2r}$ and $S_X$, gives bounds depending only on $g$ and $r$ for the format and degree of both $S_Q$ and
\[
 F_w:=S_X\cap Q^{-1}(w),
\]
uniformly in the coefficients of $Q$ and in $w$.

To bound $\#F_w$, recall that $u(x)=[\iota_\sigma(Qb_x)]$. Thus the bijection $x\mapsto b_x$ identifies $F_w$ with a subset of $u^{-1}([\iota_\sigma(w)])$. Since the nonconstant morphism $u\colon X\to C'$ has finite fibres, $F_w$ is finite. Proposition~\ref{prop:pfaffian-unions-components}(ii) now gives $\#F_w\ll_{g,r}1$.
\end{proof}

\begin{proposition}\label{prop:mult}
With the notation above, there exist constants $k_{\mathrm{mult}}(g)>0$ and $\alpha(g)\ge1$, depending only on $g$, such that
\begin{equation}\label{eq:poly}
 M(C)\le k_{\mathrm{mult}}(g)(1+\log N)^{\alpha(g)}.
\end{equation}
\end{proposition}

\begin{proof}
By \eqref{eq:principalizedfibre}, the map $u\colon X\to B'$ satisfies $\deg u^*\Theta=N$. Lemma~\ref{lem:matrixheight} therefore gives
\[
 \|Q\|_\infty\ll_{g,r}N.
\]
Put $H=\max\{2,2g\|Q\|_\infty\}$. Since $S_X\subset[0,1[^{2g}$, every $w\in S_Q\cap\ZZ^{2r}$ satisfies
\[
 H(w)=\max\{1,\|w\|_\infty\}\le H.
\]
Since $N\ge1$, we have $H\ll_{g,r}N$ and hence $1+\log H\ll_{g,r}1+\log N$. By Lemmas~\ref{lem:algpart} and~\ref{lem:latticefibres}, $S_Q$ has empty algebraic part and has format and degree bounded in terms of $g$ and $r$. Applying Theorem~\ref{thm:pfaffian-counting} to $S_Q$ gives
\begin{equation}\label{eq:rationalcount}
 \#(S_Q\cap\ZZ^{2r})
 \le \#\{w\in S_Q\cap\QQ^{2r}\mid H(w)\le H\}
 \ll_{g,r}(1+\log H)^{a(g,r)}
 \ll_{g,r}(1+\log N)^{a(g,r)}
\end{equation}
for some $a(g,r)\ge1$. By \eqref{eq:latticevaluecriterion}, $u(x)=0$ precisely when $Qb_x\in\ZZ^{2r}$. Since $x\mapsto b_x$ is a bijection from $X$ onto $S_X$, Lemma~\ref{lem:latticefibres} and \eqref{eq:rationalcount} give
\[
 \#u^{-1}(0)
 =\sum_{w\in S_Q\cap\ZZ^{2r}}\#\{b\in S_X\mid Qb=w\}
 \ll_{g,r}(1+\log N)^{a(g,r)}.
\]
Now $f^{-1}(P)\subseteq u^{-1}(0)$ by \eqref{eq:principalizedfibre}. Applying Lemma~\ref{lem:branchcount} to $C$ at $P$, we obtain
\[
 \mult_P(C)\le\#f^{-1}(P)+2g-2
 \ll_{g,r}(1+\log N)^{a(g,r)}.
\]
Since $2\le r\le g$ and $N\ge1$, we may take $\alpha(g)=\max_{2\le r\le g}a(g,r)$ and take $k_{\mathrm{mult}}(g)$ to be the maximum of the corresponding implicit constants. The resulting bound holds for every $P\in C$, which proves \eqref{eq:poly}.
\end{proof}

\paragraph{Proof of Theorem~\ref{thm:A}.}
Proposition~\ref{prop:mult} gives the asserted bound for $M(C)$. By Proposition~\ref{prop:local}, for every $P\in C$ we have
\[
 \delta_P(C)
 \le k_{\mathrm{loc}}(g)\bigl(\#f^{-1}(P)\bigr)^2
 \le k_{\mathrm{loc}}(g)M(C)^2.
\]
Taking the maximum over $P$ and applying \eqref{eq:poly} gives
\[
 \delta_{\max}(C)
 \le k_{\mathrm{loc}}(g)k_{\mathrm{mult}}(g)^2
 (1+\log N)^{2\alpha(g)}.
\]
Thus we may take $k(g)=k_{\mathrm{loc}}(g)k_{\mathrm{mult}}(g)^2$.
\qed

\begin{remark}[Finite Jacobian kernel]\label{rem:finitekernel}
Suppose that the homomorphism $J(X)\to B$ induced by $f-P$ has finite kernel. For $x_0\in f^{-1}(P)$, the Abel--Jacobi embedding $\alpha_{x_0}$ sends $f^{-1}(P)$ into this kernel, hence into $J(X)_{\mathrm{tors}}$. K\"uhne's uniform Manin--Mumford theorem \cite[Theorem~2]{Kuhne2024} bounds $r_P:=\#f^{-1}(P)$ in terms of $g$. Proposition~\ref{prop:local} then gives $\delta_P(C)\ll_g1$, independently of $L\cdot C$.

In this case one also has the explicit estimate
\[
 \delta_P(C)\le 9g^2\binom{r_P}{2}.
\]
Indeed, the isogeny $J(X)\to B$ is a local biholomorphism. Lifting the germ of $C-P$ at $0$ through the local inverse taking $0\in B$ to $0\in J(X)$ gives $r_P$ smooth branches, one on each of the translates
\[
 \alpha_{x_0}(X)-\alpha_{x_0}(x),\qquad x\in f^{-1}(P).
\]
These translates are distinct, since their germs at $0$ are distinct and each translate is smooth there. Each has degree $3g$ in the $3\Theta_J$ embedding, by Poincar\'e's formula \cite[11.2.1]{BirkenhakeLange2004} and translation invariance of the numerical polarization class.

A general linear projection to $\PP^2$ is birational on the union of these curves, has distinct image curves, and is immersive on the marked branches. Their plane image degrees are at most $3g$. The projected union of the marked germs has the same normalization as the original germ, and its local ring embeds in that of the original germ. Its $\delta$-invariant is therefore at least $\delta_P(C)$. Its branches are smooth, and B\'ezout bounds the local intersection multiplicity of each pair by $(3g)^2$. Formula~\eqref{eq:branches} gives the estimate. For $g=2$ we have $2\le\dim B\le g=2$, so the surjection $J(X)\to B$ automatically has finite kernel.
\end{remark}

\section{A sublinear bound with explicit genus dependence}\label{sec:power}

Let $(A,L)$ be a polarized complex abelian variety, let $C\subset A$ be a reduced irreducible curve, and let $f\colon X\to C$ be its normalization. We also write $f$ for the induced morphism $X\to A$. Put $g=g(X)\ge2$ and $N=L\cdot C$. For a nonconstant morphism $h\colon X'\to A$ from a smooth connected projective complex curve and a point $P\in A(\CC)$, we can define the effective divisor
\begin{equation}\label{eq:divi_mult}
 D_P(h):=\sum_{q\in h^{-1}(P)}m_q(h)[q].
\end{equation}
Here $m_q(h)$ is the local multiplicity of Definition~\ref{def:mult}, computed by extending $\mathfrak m_P\subset\OO_{A,P}$ to $\OO_{X',q}$. In particular, for the normalization $f\colon X\to C$ and for $P\in C$,
\[
 \deg D_P(f)=\mult_P(C).
\]
Now we prove a lemma that essentially compares multiplicity of points on $C$ and the dimension of $H^0(A,H^{\otimes m})$ of a very ample line bundle on $A$ with the degree of $f^*H^{\otimes m}$. Actually Lemma \ref{lem:jetdet} is very naturally viewed as a geometric version of Corvaja's interpolation-determinant approach \cite{Corvaja1997}.  In Roth's original proof one constructs an auxiliary polynomial with large index; Corvaja replaced the Siegel-lemma construction in some variants by interpolation determinants, a method originating with \cite[\S~6.1, p.~219]{Laurent1991}.

\begin{lemma}\label{lem:jetdet}
Let $H$ be a very ample line bundle on $A$. For each integer $m\ge0$, put
\[
 V_m=\operatorname{im}\bigl(H^0(A,H^{\otimes m}) \longrightarrow H^0(X,f^*H^{\otimes m})\bigr).
\]
For every $m\ge1$, every integer $T$ with $1\le T\le\dim V_m-1$, and every $P\in C$, it holds that
\begin{equation}\label{eq:jetdet}
 T\mult_P(C)\le m(H\cdot C)+(g-1)T(T-1).
\end{equation}
\end{lemma}

\begin{proof}
Fix $P\in C$. We construct a nonzero section $W_P$ on $X$, a suitable $T\times T$ Wronskian, with two competing properties. On the one hand, it vanishes to high order at the points $x$ over $P$:
\[
{\rm{ord}}_x(W_P)\ge T\,m_x(f)
\qquad\forall x\in f^{-1}(P).
\]
On the other hand, the line bundle of which $W_P$ is a section has degree exactly
\[
m(H\cdot C)+(g-1)T(T-1).
\]
Comparing these two quantities yields the lemma. The $T\times T$ Wronskian is what amplifies each local multiplicity by a factor $T$, that is 
$m_x
\rightsquigarrow
Tm_x
$. We also need translation on $A$ in order to construct a nonzero Wronskian on $X$ whose zero divisor contains $T D_P(f)$.

Consider the standard evaluation homomorphism at $P$:
\[
 \operatorname{ev}_P\colon V_m\longrightarrow (H^{\otimes m})|_P, \qquad f^*s\longmapsto s(P).
\]
By the very definition of the pull-back line bundle, we have that for any $x\in f^{-1}(P)$, the value of $f^*s$ at $x$ is $s(P)$. Since $H$ is very ample, $H^{\otimes m}$ is globally generated, hence we may choose $s_0\in H^0(A,H^{\otimes m})$ with $s_0(P)\ne0$. Thus $\operatorname{ev}_P$ is surjective onto its one-dimensional target. Then  we can choose $s_1,\ldots,s_T\in H^0(A,H^{\otimes m})$ whose pullbacks on $X$ are linearly independent elements of this kernel. In particular, $s_i(P)=0$ for $1\le i\le T$.

Consider the following meromorphic functions: $h_i=s_i/s_0$ for $1\le i\le T$. On a coordinate disk in $X$ where $f^*s_0$ is nowhere zero, $h_1\circ f,\ldots,h_T\circ f$ are holomorphic and linearly independent. Indeed, a linear relation on the disk would give the same relation among $f^*s_1,\ldots,f^*s_T$ on all $X$ by the identity theorem. By the Wronskian criterion \cite[\S18.4, p.~149]{Forster1981}, their Wronskian is nonzero at some point $y_0$ of the disk and $s_0(f(y_0))\ne 0$. This point $f(y_{0})$ must be considered as the center around which all our jets are measured. 

For $y,p\in X$, put
\[
 b_y(p)=f(y_0)+f(p)-f(y),\qquad b_P(y)=f(y_0)+P-f(y).
\]

Notice that $b_y(y)=f(y_0)-f(y)+f(y)=f(y_0)$, in other words, for every $y\in X$, the point $p=y$ is sent to the same fixed point $f(y_0)$, so $h_i\circ b_y$ is holomorphic near $p=y$, and 
for any $x\in f^{-1}(P)$, it holds that $
b_y(x)
=
f(y_0)+P-f(y)
=
b_P(y)$, that is, crucially, the difference $h_i(b_y(x))-h_i(b_P(y))$
vanishes over the fiber of $P$.
 Whenever $s_0(b_P(y))\ne0$, we have the holomorphic functions
\[
 F_i(y,p)=h_i(b_y(p))-h_i(b_P(y)),\qquad 1\le i\le T.
\]
and we can take the Wronskian of these functions in the variable $p$, holding $y$ fixed. Then we evaluate at $p=y$. More precisely, put $q=\binom{T}{2}$. In a local coordinate $z$ at $y$, define
\[
 W_P(y)=s_0(b_P(y))\, \det\!\left( \left. \frac{\partial^j F_i(y,p)}{\partial z(p)^j} \right|_{p=y} \right)_{\substack{0\le j<T\\1\le i\le T}} (dz|_y)^{\otimes q}.
\]
 We first show that the local formula for $W_P$ defines a global nontrivial holomorphic section of $K_X^{\otimes q}\otimes b_P^*H^{\otimes m}$.

We stress that the second term $h_i(b_P(y))$ of $F_i(y,p)$ does not depend on $p$ hence the rows with $j\geq 1$ are globally holomorphic. The only problematic row is at $j=0$ and that is why we multiply by $s_0(b_P(y))$.

More precisely, we first consider the open set where $b_P^*s_0\ne0$. Let $D_z$ denote the determinant in the formula for $W_P$, computed in a chosen local coordinate $z$. Under a change of coordinate from $z$ to $\zeta$, the chain rule expresses row $j$ in the new coordinate as $(dz/d\zeta)^j$ times row $j$ in the old coordinate plus a linear combination of the preceding rows. Since $q=\sum_{j=0}^{T-1}j$, we obtain
\[
 D_\zeta=\left(\frac{dz}{d\zeta}\right)^q D_z, \qquad D_\zeta(d\zeta)^{\otimes q}=D_z(dz)^{\otimes q}.
\]
Thus the local expressions $D_z(dz)^{\otimes q}$ agree on overlaps.

Multiplying by the section $b_P^*s_0$ of $b_P^*H^{\otimes m}$ gives a section of the stated line bundle, but for the moment only on this open set. 

It remains to extend $W_P$ across the zero locus of $b_P^*s_0$. Set $t=f(y_0)\in A$. The term $h_i(b_P(y))$ is independent of $p$, so it occurs only in the row $j=0$. Since $b_y(y)=t$, the $i$-th entry of this row is $h_i(t)-h_i(b_P(y))$. By linearity of the determinant in that row, we may move the factor $b_P^*s_0$ into it. Its $i$-th entry then becomes
\[
 h_i(t)\,b_P^*s_0-b_P^*s_i,
\]
which is holomorphic on all of $X$. The higher rows are already holomorphic in $y$. Indeed, $s_0(t)\ne0$ and the map $(y,p)\mapsto b_y(p)$ sends the diagonal to $t$, so $(y,p)\mapsto h_i(b_y(p))$ is holomorphic near the diagonal. Its derivatives in $p$ therefore remain holomorphic when evaluated at $p=y$. This gives the required extension of $W_P$ to $X$.

At $y_0$, we have $b_{y_0}=f$ and $b_P(y_0)=P$. Since $h_i(P)=0$, the determinant at $y_0$ is the Wronskian of $h_1\circ f,\ldots,h_T\circ f$ chosen above. As $s_0(P)\ne0$, it follows that $W_P(y_0)\ne0$. Fix $x\in f^{-1}(P)$ and choose a local parameter $z$ with $z(x)=0$. Write $u=z(y)$ and $v=z(p)$. Since $b_P(x)=t$, the functions $F_i$ are holomorphic near $(x,x)$. We claim that
\[
 F_i(y,p)=v^{m_x(f)}G_i(u,v),\qquad G_i\in\CC\{u,v\}.
\]
Indeed, the function
\[
 (y,a)\longmapsto h_i(t-f(y)+a)-h_i(t-f(y)+P)
\]
vanishes along $X\times\{P\}$. Substituting $a=f(p)$ gives $F_i(y,p)$, and the pullback of the ideal of $X\times\{P\}$ is generated by $v^{m_x(f)}$, by Definition~\ref{def:mult}.

For the Wronskian with respect to $v=z(p)$, the product rule gives
\[
 \operatorname{Wr}_v(aG_1,\ldots,aG_T) =a^T\operatorname{Wr}_v(G_1,\ldots,G_T).
\]
Indeed, the derivative rows on the left are obtained from those on the right by a lower triangular matrix with diagonal entries $a$. Taking $a=v^{m_x(f)}$ gives a factor $v^{T m_x(f)}$ before evaluation at $p=y$. Setting $v=u$, we obtain
\[
 \ord_x(W_P)\ge Tm_x(f).
\]
This holds for every $x\in f^{-1}(P)$, so $\operatorname{div}(W_P)\ge T D_P(f)$.

Finally, $b_P=\tau_{t+P}\circ[-1]\circ f$. Translation and inversion preserve the numerical class of $H^{\otimes m}$, so $\deg b_P^*H^{\otimes m}=m(H\cdot C)$. Taking degrees gives
\[
 T\mult_P(C)=T\deg D_P(f)\le\deg\operatorname{div}(W_P) =\binom{T}{2}(2g-2)+m(H\cdot C)=(g-1)T(T-1)+m(H\cdot C).
\]
\end{proof}

To apply Lemma~\ref{lem:jetdet}, we need enough independent sections in $V_m$. A lower bound for the Hilbert function of $C$ allows us to take $T$ of order $m^2$. After division by $T$, the two terms on the right of \eqref{eq:jetdet} are then of order $(H\cdot C)/m$ and $(g-1)m^2$, respectively. When $(H\cdot C)/(g-1)$ is sufficiently large, taking $m$ of order $((H\cdot C)/(g-1))^{1/3}$ makes these terms comparable.

\paragraph{Proof of Theorem~\ref{thm:B}.}
Set $H=L^{\otimes3}$ and $D=H\cdot C=3N$. Since $L$ is ample on the abelian variety $A$, Lefschetz's theorem gives that $H$ is very ample \cite[Theorem~6.5(b)]{SchnellAbelianVarieties}.

Let $h_C(m)$ denote the dimension of the degree-$m$ part of the homogeneous coordinate ring of $C$ in the embedding defined by $H$. A homogeneous polynomial of degree $m$ restricts to a section of $H^{\otimes m}$ on $A$, and its pullback to $X$ is zero precisely when the polynomial vanishes on $C$. Thus $\dim V_m\ge h_C(m)$. Since $C$ is a curve of degree $D$, Sombra's Hilbert-function bound \cite[Theorem~2.4]{Sombra1997} gives
\[
 h_C(m)\ge\binom{m+2}{2}-\binom{m-D+2}{2}\qquad(m\ge1),
\]
where the second term is zero for $m<D$. Since $\dim V_m\ge h_C(m)$ and $\dim V_0=1$, it follows that
\begin{equation}\label{eq:hilbert}
 \dim V_m\ge\binom{m+2}{2}\qquad(0\le m<D).
\end{equation}

Put $s=(2D/(g-1))^{1/3}$. If $s\ge3$, take
\[
 m=\lfloor s\rfloor-2,\qquad T=\binom{m+2}{2}-1=\frac{m(m+3)}2.
\]
We have $1\le m<D$, since $s\le(2D)^{1/3}<D$ for $D\ge3$. Thus \eqref{eq:hilbert} gives $T\le\dim V_m-1$. Moreover, $m+2\le s<m+3$, so
\[
 \frac{mD}{T}=\frac{2D}{m+3}\le\frac{2D}{s}, \qquad T-1\le\frac{(m+2)^2}{2}\le\frac{s^2}{2}.
\]
Applying \eqref{eq:jetdet} at a point of maximal multiplicity gives
\[
 M(C)\le\frac{mD}{T}+(g-1)(T-1) \le\frac{2D}{s}+\frac{g-1}{2}s^2 =\frac32(g-1)s^2.
\]
If $s<3$, Lemma~\ref{lem:trivial} gives
\[
 M(C)\le D=\frac{g-1}{2}s^3\le\frac32(g-1)s^2.
\]
In both cases,
\begin{equation}\label{stimabona}
 M(C)^3\le\frac{27}{8}(g-1)^3s^6 =\frac{27}{2}D^2(g-1) =\frac{243}{2}N^2(g-1).
\end{equation}
Finally, we use the ordinary AM–GM inequality
\[
\frac{a+b+c}{3}\ge (abc)^{1/3}
\]
that holds for any three positive numbers $a,b,c$.
Take cube roots of the estimate (\ref{stimabona}):
\begin{equation}\label{intermedio}
M(C)\le
\left(\frac{243}{2}N^2(g-1)\right)^{1/3}.
\end{equation}
and note that since $\frac{243}{2}=27\cdot\frac92$, we can write $M(C)
\le
3\left(\frac92 N^2(g-1)\right)^{1/3}$. Now put 
\[
a=\frac{\varepsilon N}{2},\qquad
b=\frac{\varepsilon N}{2},\qquad
c=18\varepsilon^{-2}(g-1).
\]
Their product is $
abc =
\frac92N^2(g-1).$ Therefore, the inequality (\ref{intermedio}) becomes exactly $
M(C)
\le
3(abc)^{1/3}=3\left[ \left(\frac{\varepsilon N}{2}\right)^2 18\varepsilon^{-2}(g-1) \right]^{1/3}$
and AM–GM says
$
M(C)
\le
\frac{\varepsilon N}{2}
+
\frac{\varepsilon N}{2}
+
18\varepsilon^{-2}(g-1),$
that is,
\begin{equation}\label{eq:additive}
M(C)\le
\varepsilon N+
18\varepsilon^{-2}(g-1).
\end{equation}
\qed

\begin{corollary}\label{cor:deltapower}
Let $C$ be a reduced irreducible curve of geometric genus $g\ge2$ in a polarized complex abelian variety $(A,L)$. Put $N=L\cdot C$. Then
\begin{equation}\label{eq:deltapower}
 \delta_{\max}(C)\le \frac{25}{2}N^{4/3}(g-1)^{2/3} +60N^{2/3}(g-1)^{7/3}.
\end{equation}
\end{corollary}

\begin{proof}
Put $M=M(C)$. By \eqref{eq:sharp} and $r_P(C)\le\mult_P(C)$,
\[
 \delta_{\max}(C) \le\binom{M}{2}+(2g-3)(6g-7)M \le\tfrac12 M^2+12(g-1)^2M.
\]
Substitute $M\le5N^{2/3}(g-1)^{1/3}$ from Theorem~\ref{thm:B}.
\end{proof}

\section{Applications}\label{sec:dioph}

For a reduced irreducible curve $C\subset A$ in a polarized complex abelian variety $(A,L)$, we write $f\colon X\to C$ for the normalization and put $g=g(X)$ and $N=L\cdot C$. We use $M(C)$ and $\delta_{\max}(C)$ as in Section~\ref{sec:intro}.

Over complex function fields, we use Theorem~\ref{thm:B} and Proposition~\ref{prop:mult} to bound GCD heights relative to constant points of $A$. Over number fields we also bound the number and orders of torsion points and the contribution of torsion singularities to the normalization defect. Finally, over $\CC$ we bound the total multiplicity of the points of $C$ in a finite arithmetic progression.

For every integer $G\ge2$, write
\begin{equation}\label{eq:genus-maxima}
\begin{aligned}
 \alpha_{\max}=\alpha_{\max}(G)&:=\max_{2\le h\le G}\alpha(h),\\
 k_{\mathrm{unif}}=k_{\mathrm{unif}}(G)&:=\max_{2\le h\le G} k_{\mathrm{mult}}(h).
\end{aligned}
\end{equation}
Here $k_{\mathrm{mult}}(h)$ and $\alpha(h)$ are the constants of Proposition~\ref{prop:mult}. Thus $k_{\mathrm{unif}}$ and $\alpha_{\max}$ depend only on $G$.

\subsection{GCD and Vojta inequalities over complex function fields}
\label{sec:gcd}

For positive integers $a$ and $b$, the exponent of a prime $p$ in $\gcd(a,b)$ is the smaller of its exponents in $a$ and $b$. Thus
\[
 \log\gcd(a,b) =\sum_p \min\{\operatorname{ord}_p(a),\operatorname{ord}_p(b)\}\log p.
\]
Over the function field $K=\CC(B)$ of a smooth projective connected complex curve $B$, the points of $B$ play the role of primes. For example, for nonzero polynomials $F,G\in\CC[t]$, one has
\[
 \deg\gcd(F,G) =\sum_{z\in\CC} \min\{\operatorname{ord}_z(F),\operatorname{ord}_z(G)\}.
\]
The degree of the GCD is thus a first example of a \emph{GCD height}, which measures the total common order of vanishing. The aim of a GCD inequality is to bound this quantity in terms of the Weil heights of the functions or maps under consideration.

A model for our results is the function-field inequality of Corvaja and Zannier. Write $b=g(B)$, let $S\subset B$ be finite, and let $u,v\in K^\times$ be $S$-units, so that all their zeros and poles belong to $S$. Suppose that $u$ and $v$ are multiplicatively independent modulo $\CC^\times$, meaning that
\[
 u^i v^j\in\CC^\times,\quad (i,j)\in\ZZ^2 \qquad\Longrightarrow\qquad i=j=0.
\]
By \cite[Corollary~2.3(i)]{CorvajaZannier2008},
\begin{equation}\label{eq:cz-gcd}
 \sum_{z\in B\setminus S} \min\{\operatorname{ord}_z(u-1),\operatorname{ord}_z(v-1)\} \le 3\bigl(2\deg(u)\deg(v)(2b-2+\#S)\bigr)^{1/3},
\end{equation}
where $\deg(u)$ and $\deg(v)$ are the degrees of the corresponding maps to $\PP^1$.

We consider the corresponding question for a polarized complex abelian variety $(A,L)$ of dimension $n\ge2$ and a point $P\in A(\CC)$. Throughout this subsection we fix the constant model $\mathcal A=A\times B$ of $A_K$ and the line bundle $\mathcal L=\operatorname{pr}_A^*L$ on $\mathcal A$, which extends $L_K$. By properness, restriction to the generic fibre gives a bijection between sections of the projection $\mathcal A\to B$ and $K$-rational points of $A_K$. Every such section is the graph $s_x(z)=(x(z),z)$ of a unique morphism $x\colon B\to A$. We also write $x$ for the corresponding $K$-rational point. Its Weil height for the chosen model is
\[
 h_L(x):=\deg_B(s_x^*\mathcal L)=\deg_B(x^*L).
\]
Suppose that $x\not\equiv P$. Using the divisor $D_P(x)$ defined in \eqref{eq:divi_mult}, we define the \emph{GCD height of $x$ relative to $P$} by
\begin{equation}\label{eq:gcd-definition}
 G_P(x):=\deg D_P(x)=\sum_{z\in x^{-1}(P)}m_z(x).
\end{equation}
Thus $G_P(x)$ counts the points at which $x$ takes the value $P$, with the multiplicities $m_z(x)$. A constant map with value different from $P$ has $G_P(x)=h_L(x)=0$.

Let $\phi=(u,v)\colon B\setminus S\to\mathbb G_m^2$. The local parameters
$U-1,V-1$ at $(1,1)$ pull back to $u-1,v-1$, so the left-hand side of
\eqref{eq:cz-gcd} is $\sum_{z\in\phi^{-1}((1,1))}m_z(\phi)$.
This is the sum in \eqref{eq:gcd-definition} with $x$ replaced by
$\phi$ and $P$ by $(1,1)$.

Our aim is to bound $G_P(x)$ in terms of $h_L(x)$ and the genus of $B$, uniformly in the polarized target and the point $P$. The link with the preceding sections is that both heights can be computed on the normalization of the image curve. Passing from the normalization to $B$ multiplies both quantities by the same degree.

\begin{lemma}\label{lem:gcd-multiplicity}
Let $x\colon B\to A$ be nonconstant, let $C=x(B)$ with its reduced structure, and write $x=f\circ\rho$, where $f\colon X\to C$ is the normalization  and $\rho\colon B\to X$ is the unique morphism given by the universal
property of $f$. Put $e=\deg\rho$, $g=g(X)$ and $N=L\cdot C$. Then
\begin{equation}\label{eq:gcd-multiplicity}
 h_L(x)=eN,\qquad G_P(x)=e\mult_P(C),\qquad \frac{G_P(x)}{h_L(x)}=\frac{\mult_P(C)}{N},
\end{equation}
where $\mult_P(C)=0$ if $P\notin C$. Moreover,
\begin{equation}\label{eq:gcd-rh}
 e(g-1)\le b-1.
\end{equation}
\end{lemma}

\begin{proof}
Since $\rho\colon B\to X$ is finite of degree $e$, we have $\deg_B x^*L=e\deg_X f^*L=eN$. For $P\in C$ and $z\in x^{-1}(P)$, pullback along $\rho$ multiplies the order at $\rho(z)$ by the ramification index $e_z(\rho)$. Thus $m_z(x)=e_z(\rho)m_{\rho(z)}(f)$, and
\[
 D_P(x)=\rho^*D_P(f).
\]
By Definition~\ref{def:mult}, $\deg D_P(f)=\mult_P(C)$. Hence $G_P(x)=e\mult_P(C)$. If $P\notin C$, both sides vanish. Finally, Riemann--Hurwitz gives $2b-2=e(2g-2)+\deg R_\rho$, proving \eqref{eq:gcd-rh}.
\end{proof}

A direct application of Theorems~\ref{thm:A} and~\ref{thm:B} via
Lemma~\ref{lem:gcd-multiplicity} gives the following bounds.

\begin{theorem}[GCD bounds]\label{thm:gcd-bounds}
Let $(A,L)$ be a polarized complex abelian variety and let
$x\colon B\to A$ be a morphism whose reduced image has geometric
genus at least two. Put $b=g(B)$ and let $e$ be the degree of $x$
over the normalization of its image. For every $P\in A(\CC)$,
the following hold.
\begin{itemize}
\item[(i)] With $k_{\mathrm{unif}}(b)$ and $\alpha_{\max}(b)$ as in
\eqref{eq:genus-maxima}, one has
\begin{equation}\label{eq:gcd-polylog}
 \begin{aligned}
 G_P(x)
 &\le k_{\mathrm{unif}}(b)e
       \left(1+\log\frac{h_L(x)}e\right)^{\alpha_{\max}(b)}\\
 &\le k_{\mathrm{unif}}(b)(b-1)
       \bigl(1+\log h_L(x)\bigr)^{\alpha_{\max}(b)}.
 \end{aligned}
\end{equation}

\item[(ii)] One has
\begin{equation}\label{eq:gcd-power}
 G_P(x)\le 5h_L(x)^{2/3}(b-1)^{1/3},
\end{equation}
and, for every $\eta>0$,
\begin{equation}\label{eq:gcd-additive}
 G_P(x)\le\eta h_L(x)+18\eta^{-2}(b-1).
\end{equation}
\end{itemize}
\end{theorem}

\begin{proof}
Write $C=x(B)$, $g=g(C)$, and $N=L\cdot C$. By
Lemma~\ref{lem:gcd-multiplicity}, we have $G_P(x)=e\mult_P(C)$,
$h_L(x)=eN$, and $e(g-1)\le b-1$. Since $2\le g\le b$ and
$e\le b-1$, Theorem~\ref{thm:A} gives \eqref{eq:gcd-polylog}.

By Theorem~\ref{thm:B},
\[
 G_P(x)^3\le \frac{243}{2}(eN)^2e(g-1)
 \le \frac{243}{2}h_L(x)^2(b-1).
\]
Taking cube roots gives \eqref{eq:gcd-power}, since $243/2<5^3$.
Multiplying \eqref{eq:additive} by $e$ and using $eN=h_L(x)$
and $e(g-1)\le b-1$ gives \eqref{eq:gcd-additive}.
\end{proof}
\begin{corollary}\label{cor:gcd-exceptional}
Let $(A,L)$ be a polarized complex abelian variety of dimension at least
two, let $P\in A(\CC)$, and let $\varepsilon>0$. Put
\begin{equation}\label{eq:gcd-exceptional}
 Z_{\varepsilon,P}:=\{P\}\cup
 \bigcup_{\substack{E\subset A\ \mathrm{elliptic\ subgroup}\\
                   L\cdot E<2/\varepsilon}}(P+E).
\end{equation}
This is a proper closed subset of $A$. Let $x\colon B\to A$ be a
morphism with $x(B)\not\subseteq Z_{\varepsilon,P}$, and put $b=g(B)$.
If $b\ge2$, then
\[
 G_P(x)\le\varepsilon h_L(x)
 +O_b\bigl((1+\log^+(1/\varepsilon))^{\alpha_{\max}(b)}\bigr),
\]
where $\alpha_{\max}(b)$ is as in \eqref{eq:genus-maxima} and
$\log^+s=\max\{\log s,0\}$. If $b\le1$, then
$G_P(x)\le\varepsilon h_L(x)$.
\end{corollary}

\begin{proof}
Choose a very ample power $L^{\otimes m}$. In the corresponding
projective embedding, every elliptic subgroup $E$ occurring in
\eqref{eq:gcd-exceptional} has degree $m(L\cdot E)<2m/\varepsilon$.
By \cite[Proposition~4.1]{Remond2000Lang}, only finitely many such $E$
occur. Thus $Z_{\varepsilon,P}$ is closed and has dimension at most one.
Since $\dim A\ge2$, it is proper.

If $x(B)$ avoids $P$, then $G_P(x)=0$. Suppose that $x(B)$ contains
$P$. The hypothesis $x(B)\not\subseteq Z_{\varepsilon,P}$ excludes the
constant map with value $P$. If the image has geometric genus one,
it is a smooth translate $P+E$ of an elliptic subgroup. Since this
translate is not contained in $Z_{\varepsilon,P}$, we have
$L\cdot E\ge2/\varepsilon$. By \eqref{eq:gcd-multiplicity},
\[
 G_P(x)=\frac{h_L(x)}{L\cdot E}
 \le\frac{\varepsilon}{2}h_L(x).
\]
These cases cover $b\le1$, since $A$ contains no rational curves and
\eqref{eq:gcd-rh} forces $b\ge2$ for an image of geometric genus at
least two. By Theorem~\ref{thm:gcd-bounds}(i),
\[
 G_P(x)\le k\bigl(1+\log h_L(x)\bigr)^{\alpha_{\max}(b)}
\]
for some $k$ depending only on $b$. For $k,\alpha>0$, we use the elementary estimate
\begin{equation}\label{eq:polylog-eps}
 k(1+\log t)^\alpha
 \le\varepsilon t+
 O_{k,\alpha}\bigl((1+\log^+(1/\varepsilon))^\alpha\bigr)
 \qquad(t\ge1,\ \varepsilon>0)
\end{equation}
applied  with $t=h_L(x)$ and $\alpha=\alpha_{\max}(b)$.
\end{proof}

For comparison, Guoquan Gao in \cite{Gao2026} considers an arbitrary abelian variety $A'/K$,
an ample line bundle $L'$ on $A'$, and a closed subscheme $Y\subset A'$
of codimension at least two. Fix models $\mathcal A'$, $\mathcal L'$,
and $\mathcal Y$ defining the heights $h_{L'}$ and $h_Y$. Gao proves
that for every $\varepsilon>0$ there is a proper closed subset
$Z_\varepsilon\subset A'$ such that, for every finite extension $K'/K$,
\[
 h_Y(x)\le\varepsilon h_{L'}(x)
   +O_{\varepsilon,K',\mathcal A',\mathcal L',\mathcal Y}(1)
 \qquad\bigl(x\in(A'\setminus Z_\varepsilon)(K')\bigr).
\]
The exceptional set is independent of $K'$. The additive term may
depend on the full function field $K'=\CC(B')$, and hence on the
curve $B'$ itself \cite[\S1.2 and Theorems~1.1 and~4.13]{Gao2026}.

Corollary~\ref{cor:gcd-exceptional} treats the special case
$A'=A_K$, $L'=L_K$, and $Y=\{P\}_K$. On the constant model fixed
above, the closure of $Y$ is $\{P\}\times B$, whose pullback by $s_x$
is $D_P(x)$. Thus $h_Y(x)=\deg D_P(x)=G_P(x)$. For
$b=g(B)\ge2$, our additive term is
\[
 O_b\bigl((1+\log^+(1/\varepsilon))^{\alpha_{\max}(b)}\bigr).
\]
Thus for fixed $\varepsilon$ and $b$, the same bound applies to
every base curve of genus $b$, every constant polarized target
$(A,L)$, and every point $P$. For $b\le1$, the additive term
can be taken to be zero.

Let $\beta_P\colon\widetilde A_P\to A$ be the blow-up at $P$, with
exceptional divisor $E_P$. If $x\not\equiv P$, the scheme-theoretic
inverse image of $P$ is the effective Cartier divisor $D_P(x)$.
The universal property of the blow-up gives a unique lift
$\widetilde x\colon B\to\widetilde A_P$ with
$\widetilde x^*E_P=D_P(x)$. This realizes Silverman's interpretation
of the GCD height as the height of the exceptional divisor
\cite[\S2, Definition~2]{Silverman2005}. Since $K_A$ is trivial, the
canonical divisor formula gives $K_{\widetilde A_P}\sim(n-1)E_P$
\cite[\S4]{Silverman2005}. Thus
\begin{equation}\label{eq:gcd-canonical}
 \deg\widetilde x^*E_P=G_P(x),\qquad
 \deg\widetilde x^*K_{\widetilde A_P}=(n-1)G_P(x).
\end{equation}

Choose a positive integer $a$ such that
$H_P:=a\beta_P^*L-E_P$ is ample. The same $a$ works for every $P$,
since translation identifies the blow-ups and preserves the numerical
class of $L$. For $x\not\equiv P$,
\[
 \deg\widetilde x^*H_P=a h_L(x)-G_P(x).
\]

\begin{corollary}\label{cor:vojta}
Let $0<\varepsilon\le1$, let $\widetilde x\colon B\to\widetilde A_P$ be
a morphism, and put $b=g(B)$ and $x=\beta_P\circ\widetilde x$.
\begin{itemize}
\item[(i)] If $x$ is constant or its image has geometric genus at
least two, then
\begin{equation}\label{eq:vojta-varying}
 \deg\widetilde x^*K_{\widetilde A_P}
 \le\varepsilon\deg\widetilde x^*H_P
 +\frac{18n^3}{a^2\varepsilon^2}\max\{b-1,0\}.
\end{equation}

\item[(ii)] Let $W_{\varepsilon,P}$ be the union of the strict
transforms of the translates $P+E$ for elliptic subgroups $E\subset A$
with
\[
 L\cdot E<\frac{2(n-1+\varepsilon)}{\varepsilon a}.
\]
This is a proper closed subset independent of $B$. If
$\widetilde x(B)\not\subseteq W_{\varepsilon,P}$ and $b\ge2$, then
\begin{equation}\label{eq:vojta-bounded}
 \deg\widetilde x^*K_{\widetilde A_P}
 \le\varepsilon\deg\widetilde x^*H_P
 +O_{n,b}\bigl((1+\log(1/\varepsilon))^{\alpha_{\max}(b)}\bigr).
\end{equation}
For $b\le1$, the same inequality holds with zero additive term.
\end{itemize}
\end{corollary}

\begin{proof}
If $x$ is constant with value different from $P$, then $\widetilde x$
is constant and both degrees vanish. If $x\equiv P$, then
$\widetilde x(B)\subseteq E_P$. The restriction
$\OO(E_P)|_{E_P}\simeq\OO_{\PP^{n-1}}(-1)$ gives
$\deg\widetilde x^*K_{\widetilde A_P}\le0$, and ampleness gives
$\deg\widetilde x^*H_P\ge0$.

Now suppose that $x$ is nonconstant and set
$\eta=\varepsilon a/(n-1+\varepsilon)$. The height identities give
\[
 \deg\widetilde x^*K_{\widetilde A_P}
 -\varepsilon\deg\widetilde x^*H_P
 =(n-1+\varepsilon)\bigl(G_P(x)-\eta h_L(x)\bigr).
\]
For~(i), apply \eqref{eq:gcd-additive} and use
$n-1+\varepsilon\le n$.

For~(ii), $W_{\varepsilon,P}$ is the union of the strict transforms
of the elliptic translates in $Z_{\eta,P}$. By
Corollary~\ref{cor:gcd-exceptional}, this union is finite, hence
proper and closed. If $x(B)$ is contained in $Z_{\eta,P}$, its image
equals one of those translates. The lift then lies in the strict
transform, since $\beta_P$ is an isomorphism away from $P$.
Thus the hypothesis in~(ii) gives
$x(B)\not\subseteq Z_{\eta,P}$, and we may apply
Corollary~\ref{cor:gcd-exceptional} with slope $\eta$. Since $a\ge1$,
we have $\eta\ge\varepsilon/n$ and hence
\[
 1+\log^+(1/\eta)\le1+\log(1/\varepsilon)+\log n.
\]
This proves \eqref{eq:vojta-bounded} with an implied constant depending
only on $n$ and $b$. For $b\le1$, the GCD corollary gives zero additive
term.
\end{proof}

For fixed $K=\CC(B)$, part~(ii) gives the rational-point inequality
predicted by Vojta for $(\widetilde A_P)_K$ with zero boundary.
The qualitative inequality also follows from Gao's GCD bound
\cite[Theorem~1.1]{Gao2026}. Part~(ii) specifies the exceptional locus
and makes the remainder uniform over base curves of genus $b$ and
polarized targets of dimension $n$.

Let $K_0=\CC(t)$ and let $Q$ be an algebraic point of
$(\widetilde A_P)_{K_0}$. Write $K=K_0(Q)=\CC(B)$ for its field of
definition, and let $\pi\colon B\to\PP^1$ be the corresponding cover
of degree $d=[K:K_0]$. The point $Q$ determines a morphism
$\widetilde x\colon B\to\widetilde A_P$. For a Cartier divisor $M$
on $\widetilde A_P$, the height over $K_0$ associated to the constant
model is
\[
 h_M(Q)=\frac{\deg_B\widetilde x^*M}{d}.
\]
By Riemann--Hurwitz, the normalized discriminant is
\begin{equation}\label{eq:normalized-ramification}
 d_{K/K_0}=\frac{\deg R_\pi}{d}=2+\frac{2g(B)-2}{d}.
\end{equation}
For fixed $\varepsilon>0$ and a fixed upper bound on the degree
$d=[K:K_0]$, Vojta's conjecture with zero boundary predicts
\begin{equation}\label{eq:vojta-algebraic}
 h_{K_{\widetilde A_P}}(Q)
 \le \varepsilon h_{H_P}(Q)+d_{K/K_0}+O(1)
\end{equation}
outside a proper closed subset
\cite[Conjecture~2.1, eq.~(2.1.1)]{Vojta1998}.

Part~(ii) gives an estimate for fields of definition of bounded genus
$b=g(B)$, with no upper bound on $d$. For $0<\varepsilon\le1$,
dividing \eqref{eq:vojta-bounded} by $d$ gives
\[
 h_{K_{\widetilde A_P}}(Q)
 \le \varepsilon h_{H_P}(Q)+O_{n,b,\varepsilon}(d^{-1})
 \qquad\bigl(Q\notin(W_{\varepsilon,P})_{K_0}\bigr).
\]
The additive term is zero for $b\le1$. The implied constant is
uniform for bounded $b$, and the exceptional locus $W_{\varepsilon,P}$
is explicit and independent of both $b$ and $d$.

When $b$ is bounded, the discriminant $d_{K/K_0}=2+(2b-2)/d$ is
itself bounded, so it can be absorbed into the $O(1)$ term in
\eqref{eq:vojta-algebraic}. The quantitative gain in part~(ii) is
that its error decays as $d$ increases. The bounded-genus hypothesis
is a separate restriction: even double covers of $\PP^1$ can have
arbitrarily large genus. Under the image hypothesis of part~(i), dividing
\eqref{eq:vojta-varying} by $d$ and using
\eqref{eq:normalized-ramification} gives
\[
 h_{K_{\widetilde A_P}}(Q)
 \le \varepsilon h_{H_P}(Q)
 +\frac{9n^3}{a^2\varepsilon^2}\max\{d_{K/K_0}-2,0\}.
\]
Thus part~(i) gives an explicit bound linear in the discriminant.
Vojta's conjecture \eqref{eq:vojta-algebraic} predicts coefficient
one for the discriminant.

\subsection{Polylogarithmic bounds for torsion points}\label{sec:torsion}

Let $x\colon B\to A$ be a nonconstant morphism from a smooth projective
complex curve. Since $[m]$ is \'etale with fibre $A[m]$ over the origin,
we have an equality of divisors on $B$
\begin{equation}\label{eq:torsion-pullback}
 D_0([m]\circ x)=\sum_{P\in x(B)\cap A[m]}D_P(x).
\end{equation}
Indeed, at each point of $x^{-1}(P)$ the two sides have the same
multiplicity, since $[m]$ is a local isomorphism at $P$.
For the normalization $f$ of a curve $C\subset A$, taking degrees identifies the total multiplicity of its $m$-torsion points with $G_0([m]\circ f)$. We bound this height by Theorem~\ref{thm:gcd-bounds}(i).

Throughout this subsection, fix an integer $G\ge2$ and write
$\alpha=\alpha_{\max}(G)$ as in \eqref{eq:genus-maxima}.

\begin{lemma}\label{lem:torsion-multiplication}
Let $(A,L)$ be a polarized complex abelian variety and let $C\subset A$
be a reduced irreducible curve with $2\le g(C)\le G$. Put $N=L\cdot C$.
For every $m\ge1$,
\begin{equation}\label{eq:torsion-packet}
 \sum_{P\in C\cap A[m]}\mult_P(C)
 \ll_G \bigl(1+\log(m^2N)\bigr)^\alpha.
\end{equation}
\end{lemma}

\begin{proof}
Let $f\colon X\to C$ be the normalization, put $x_m=[m]\circ f$, and
write $D=[m]C$ with its reduced structure. By \eqref{eq:torsion-pullback}
and Lemma~\ref{lem:gcd-multiplicity},
\begin{equation}\label{eq:torsion-mult-sum}
 \sum_{P\in C\cap A[m]}\mult_P(C)
 =G_0(x_m)=\deg(C\to D)\mult_0(D).
\end{equation}
The curve $D$ has geometric genus at least two. Indeed, $A$ contains
no rational curves, and if $D$ were an elliptic translate, then
$[m]^{-1}(D)$ would be a finite union of elliptic translates, one of
which would be $C$. Since $[m]^*L\equiv m^2L$, we have
$h_L(x_m)=m^2N$. Theorem~\ref{thm:gcd-bounds}(i), applied to $x_m$
with $g(X)=g(C)\le G$, now gives \eqref{eq:torsion-packet}.
\end{proof}

Now let $A$ be defined over a number field $k$, and fix an embedding
$\bar k\hookrightarrow\CC$. By Masser's theorem there is an exponent
$\lambda>0$, depending only on $\dim A$, such that
\begin{equation}\label{eq:masser-orbit}
 \ord(P)\ll_{A/k}[k(P):k]^\lambda
 \qquad\bigl(P\in A(\bar k)_{\mathrm{tors}}\bigr)
\end{equation}
\cite[Theorem, p.~154, and Corollary~(ii), p.~156]{Masser1984}.

\begin{corollary}
\label{cor:torsion}
Let $F/k$ be an extension of degree at most $d$, let $C\subset A_F$
be a geometrically integral curve with $2\le g(C)\le G$, and put
$N=L\cdot C$ for an ample line bundle $L$ on $A$. The set
\[
 C_{\mathrm{tors}}:=C(\bar k)\cap A(\bar k)_{\mathrm{tors}}
\]
is finite. Let $T$ be the largest order of a point in $C_{\mathrm{tors}}$,
with $T=1$ if this set is empty. Then
\begin{align}
 T &\ll (1+\log N)^{\lambda\alpha},
 \label{eq:torsion-order}\\
 \sum_{P\in C_{\mathrm{tors}}}\mult_P(C)
 &\ll (1+\log N)^{(\lambda+1)\alpha},
 \label{eq:torsion-mult}\\
 \sum_{P\in C_{\mathrm{tors}}}\delta_P(C)
 &\ll (1+\log N)^{(\lambda+2)\alpha}.
 \label{eq:torsion-delta}
\end{align}
The implied constants depend only on $A/k$, $G$, and $d$. In particular,
they are uniform in the polarization $L$ and the curve $C$.
\end{corollary}

\begin{proof}
Let $P\in C_{\mathrm{tors}}$ have order $m$. Its $[F(P):F]$ conjugates
over $F$ all lie in $C\cap A[m]$. Since $k(P)\subseteq F(P)$ and $[F:k]\le d$, the tower formula gives
\[
 [k(P):k]\le [F(P):k]=[F(P):F][F:k]\le d[F(P):F].
\]
By Masser's estimate, $m^{1/\lambda}\ll_{A/k}[k(P):k]$. On the other hand, each of the $[F(P):F]$ distinct conjugates of $P$ over $F$ lies in $C\cap A[m]$ and contributes at least one to the sum in \eqref{eq:torsion-packet}. Hence
\[
 m^{1/\lambda}
 \ll_{A/k,d} [F(P):F]
 \le \sum_{Q\in C\cap A[m]}\mult_Q(C)
 \ll_G \bigl(1+\log(m^2N)\bigr)^\alpha.
\]
Equivalently
\[
 m^{1/(\lambda\alpha)}
 \ll_{A/k,G,d} 1+\log N+2\log m.
\]
For sufficiently large $m$, the logarithmic term can be absorbed into
the left-hand side, since $\log m=o(m^{1/(\lambda\alpha)})$. This
proves \eqref{eq:torsion-order}. It also proves finiteness, since there
are only finitely many points of bounded order on $A$.

Every torsion point is counted in \eqref{eq:torsion-packet} when $m$
is its order. Summing that estimate over $1\le m\le T$ gives
\[
 \sum_{P\in C_{\mathrm{tors}}}\mult_P(C)
 \ll_G T\bigl(1+\log(T^2N)\bigr)^\alpha.
\]
By \eqref{eq:torsion-order}, $\log T\ll_{A/k,G,d}1+\log N$, which
gives \eqref{eq:torsion-mult}. Finally, Proposition~\ref{prop:local}
and Theorem~\ref{thm:A} give
\[
 \delta_P(C)\ll_G \mult_P(C)^2
 \le M(C)\mult_P(C)
 \ll_G (1+\log N)^\alpha\mult_P(C).
\]
Summing over $C_{\mathrm{tors}}$ proves \eqref{eq:torsion-delta}.
\end{proof}

The bound on $[F:k]$ is needed for \eqref{eq:torsion-order}. Indeed, translating a fixed curve through $0$ by torsion points of increasing order preserves its degree and genus, and each translate contains the torsion point used to define it.

For comparison, Galateau and Mart\'inez prove
$\#C_{\mathrm{tors}}\ll_{A,L,k}N^2$ for every curve that is not a
torsion translate of an elliptic subgroup, with no restriction on its
genus or field of definition
\cite[Theorem~1.12]{GalateauMartinez2024}.
For curves of bounded genus defined over extensions of bounded degree,
\eqref{eq:torsion-mult} gives a polylogarithmic bound in $N$ even
when the points are counted with multiplicity.

Let $f\colon X\to C\subset A$ be the normalization and write $g=g(X)\ge2$. For $x_0\in X$, the Abel--Jacobi embedding $\alpha_{x_0}\colon X\hookrightarrow J(X)=\Pic^0(X)$ sends $x$ to $\OO_X(x-x_0)$. K\"uhne's theorem bounds the number of torsion points on $\alpha_{x_0}(X)$ by a constant depending only on $g$, uniformly in $X$ and $x_0$ \cite[Theorem~2]{Kuhne2024}. The same bound holds for the total multiplicity of the torsion points on $C$ when the induced homomorphism $\phi\colon J(X)\to A$ has finite kernel. Corollary~\ref{cor:torsion} also applies when $\ker\phi$ has positive dimension.

\subsection{Intersections with arithmetic progressions}\label{sec:arithmetic-progressions}

For $P,Q\in A(\CC)$ and an integer $r\ge1$, put
\[
 \mathcal P_r(P,Q)=\{P+jQ\mid j\in\ZZ,\ 0\le j<r\}.
\]
How many points of this progression can lie on $C$, counted with their multiplicities on the curve? Since the progression contains at most $r$ distinct points, Proposition~\ref{prop:mult} gives
\[
 \sum_{Z\in C\cap\mathcal P_r(P,Q)}\mult_Z(C)
 \le \#\bigl(C\cap\mathcal P_r(P,Q)\bigr)\,M(C)
 \le rM(C)
 \ll_g r(1+\log N)^{\alpha(g)}.
\]
Counting the intersection points together gives a bound polynomial in $1+\log N+\log r$. It holds for every starting point $P$ and step $Q$, with no restriction on the spacing of the indices at which the progression meets $C$.

\begin{proposition}\label{prop:progression-count}
For every $g\ge2$ there are constants $c(g)>0$ and $\kappa(g)\ge1$ with the following property. Let $C$ be a reduced irreducible curve of geometric genus $g$ in a polarized complex abelian variety $(A,L)$, and put $N=L\cdot C$. For all $P,Q\in A(\CC)$ and every integer $r\ge1$, one has
\begin{equation}\label{eq:progression-count}
 \sum_{Z\in C\cap\mathcal P_r(P,Q)}\mult_Z(C)
 \le c(g)\bigl(1+\log N+\log r\bigr)^{\kappa(g)}.
\end{equation}
The sum is over distinct points, including when $Q$ is torsion.
\end{proposition}

\begin{proof}
Put $S=C\cap\mathcal P_r(P,Q)$ and assume that $S$ is nonempty. Let $j_0$ be the least integer in $[0,r)$ for which $P_0:=P+j_0Q$ lies on $C$. Let $B\subseteq A$ be the abelian subvariety generated by $C-P_0$, and write
\[
 \{a\in\ZZ\mid aQ\in B\}=d\ZZ,\qquad d\ge0,\qquad Q_B=dQ.
\]
If $0\le j<r$ and $P+jQ\in C$, then $(j-j_0)Q\in B$. For $d>0$ this gives $j-j_0=dn$ with $0\le n<r$. For $d=0$ it gives $j=j_0$, and we take $n=0$. Thus every $Z\in S$ has an expression
\begin{equation}\label{eq:progression-anchor}
 Z=P_0+nQ_B,\qquad n\in\ZZ,\quad 0\le n<r.
\end{equation}

Let $f\colon X\to C$ be the normalization and choose $x_0\in f^{-1}(P_0)$. Apply the construction of Section~\ref{sec:count} to $f-P_0$, with Abel--Jacobi base point $x_0$. Write $h=\dim B$, so $2\le h\le g$. Let $\pi\colon B\to B'$ be the isogeny onto the principally polarized target, $\sigma$ its reduced period matrix, $\phi\colon J(X)\to B'$ the induced homomorphism, and $\phi_*$ the matrix of $\phi$ in the reduced homology bases. This is the matrix denoted $Q$ in Section~\ref{sec:count}; in the present proof the letter $Q$ denotes the step of the progression. For the Betti representative $b_x\in S_X$ of $\alpha_{x_0}(x)$ we have
\[
 \pi(f(x)-P_0)=(p_\sigma\circ\iota_\sigma)(\phi_*b_x),
 \qquad \ker(p_\sigma\circ\iota_\sigma)=\ZZ^{2h}.
\]
By Lemmas~\ref{lem:algpart} and~\ref{lem:latticefibres}, $S_\phi:=\phi_*(S_X)$ has empty algebraic part and has format and degree bounded in terms of $g$. The same fibre estimate gives
\begin{equation}\label{eq:progression-fibres}
 \#\{x\in X\mid \phi_*b_x=w\}\ll_g1\qquad(w\in S_\phi),
\end{equation}
since $h\le g$ and $x\mapsto b_x$ is a bijection from $X$ onto $S_X$.

Let $\beta\in[0,1[^{2h}$ be the Betti representative of $\pi(Q_B)$. For $x\in f^{-1}(S)$, choose $n$ as in \eqref{eq:progression-anchor} with $Z=f(x)$. Then $\phi_*b_x$ and $n\beta$ represent the same point of $B'$, so
\[
 \phi_*b_x=n\beta+k\qquad\text{for some }k\in\ZZ^{2h}.
\]
The coordinates of $\beta$ may be irrational, but the pair $(n,k)$ is integral. To count its possible images, put
\[
 \ell_\beta\colon\RR\times\RR^{2h}\longrightarrow\RR^{2h},
 \qquad (t,v)\longmapsto t\beta+v,\qquad
 Y_\beta=\ell_\beta^{-1}(S_\phi).
\]
By Proposition~\ref{prop:pfaffian-semialgebraic-operations}(ii), the set $Y_\beta$ has format and degree bounded in terms of $g$, uniformly in $\beta$.

Each pair $(n,k)$ above lies in $Y_\beta$. Since $0\le n<r$, $b_x\in[0,1[^{2g}$ and $\beta\in[0,1[^{2h}$, we have $\|k\|_\infty\le 2g\|\phi_*\|_\infty+r$. Its height is therefore at most $K:=2+r+2g\|\phi_*\|_\infty$. Lemma~\ref{lem:matrixheight} gives $\|\phi_*\|_\infty\ll_{g,h}N$. As $h\le g$ and $N,r\ge1$, it follows that
\begin{equation}\label{eq:progression-height}
 K\ll_g N+r,\qquad 1+\log K\ll_g 1+\log N+\log r.
\end{equation}

For each $w\in S_\phi$, the fibre $\ell_\beta^{-1}(w)$ is the line $\{(t,w-t\beta)\mid t\in\RR\}$. Thus $Y_\beta$ is covered by lines, whereas its image $\ell_\beta(Y_\beta)=S_\phi$ has empty algebraic part. We may therefore apply Corollary \ref{cor:pfaffian-block-images}, the consequence of the block-counting theorem proved in the appendix. It gives
\[
 \#\{\ell_\beta(n,k)\mid (n,k)\in Y_\beta\cap\ZZ^{1+2h},\
                          H(n,k)\le K\}
 \ll_g(1+\log K)^{\kappa(g)}
\]
for some $\kappa(g)\ge1$. Every $\phi_*b_x$ with $f(x)\in S$ is one of these values. By \eqref{eq:progression-fibres}, each value accounts for at most $O_g(1)$ points of $X$. Hence $\#f^{-1}(S)\ll_g(1+\log K)^{\kappa(g)}$.

Finally, Lemma~\ref{lem:branchcount} gives $\mult_Z(C)\le\#f^{-1}(Z)+2g-2\le(2g-1)\#f^{-1}(Z)$ for every $Z\in S$. Summing over these distinct points gives
\[
 \sum_{Z\in S}\mult_Z(C)\le(2g-1)\#f^{-1}(S).
\]
Together with \eqref{eq:progression-height}, this proves \eqref{eq:progression-count}.
\end{proof}

\begin{corollary}\label{cor:consecutive-progression}
If $C$ contains $r$ distinct points $P,P+Q,\ldots,P+(r-1)Q$, then
\[
 r\ll_g(1+\log N)^{\kappa(g)}.
\]
\end{corollary}

\begin{proof}
Each point contributes at least one to \eqref{eq:progression-count}, so $r\le c(g)(1+\log N+\log r)^{\kappa(g)}$. If $r\le N$, the assertion follows from $\log r\le\log N$. If $r>N$, then $r\le c(g)(1+2\log r)^{\kappa(g)}$, which bounds $r$ by a constant depending only on $g$.
\end{proof}

For comparison, the uniform Mordell--Lang theorem of Gao, Ge and K\"uhne \cite[\S1.1, equation~(1.2)]{GaoGeKuhne2026} bounds the number of distinct points in the entire intersection $C\cap(P+\langle Q\rangle)$ by a function of $g$ and $N$. Indeed, choose $P_0$ in this intersection if it is nonempty, and apply their theorem to $C-P_0$ in the abelian subvariety $B$ it generates, with the subgroup $\langle Q\rangle\cap B$. This subgroup has rank at most one, $\dim B\le g$, and $C-P_0$ has degree $N$ for the translated polarization restricted to $B$. Since $g\ge2$, the curve contains no positive-dimensional abelian coset. Their theorem leaves the dependence on $N$ unspecified. For a segment of length $r$, \eqref{eq:progression-count} gives a polylogarithmic bound in $N$ and $r$ for the total multiplicity.

If the homomorphism $\phi\colon J(X)\to B$ induced by $f-P_0$ is an isogeny, the entire coset admits a stronger bound. With the Abel--Jacobi map based at $x_0\in f^{-1}(P_0)$, the points of $X$ above $P+\langle Q\rangle$ are exactly those whose Abel--Jacobi classes belong to $\phi^{-1}(\langle Q\rangle\cap B)$. This subgroup has rank at most one because $\ker\phi$ is finite. The quantitative theorem of Yu, Yuan and Zhou \cite[Theorem~1.2]{YuYuanZhou2026} therefore bounds the number of these points by $O(g^8)$, with an absolute implied constant. Since $\phi$ is \'etale, every branch of $C$ is smooth, so the same bound holds for the total multiplicity in the entire coset. When $\ker\phi$ has positive dimension, the inverse image contains $\ker\phi(\CC)$ and has infinite rank. Proposition~\ref{prop:progression-count} applies in this case as well.

\clearpage
\appendix
\phantomsection
\addcontentsline{toc}{section}{Appendices}
\section{Pfaffian o-minimality and point counting}\label{sec:pfaffian}

Section~\ref{sec:count} counts lattice points in a linear image of
$S_X$ and bounds the sizes of the fibres above them. Both estimates
use the \emph{restricted sub-Pfaffian complexity} of $S_X$, measured
by the format and degree of a presentation
(see Subsection~\ref{sec:A2}).

\subsection{Restricted Pfaffian functions and their projections}

A box is a product of nonempty real intervals. It is open, closed or bounded if each factor has the corresponding property. Write $I=[0,1]$. 

\begin{definition}
On an open box $U\subseteq\RR^n$, a \emph{Pfaffian chain} of length $s$ is a tuple of real analytic functions $f_1,\ldots,f_s\colon U\to\mathbb R$ such that
\[
 \frac{\partial f_i}{\partial t_j}(t) =P_{ij}(t,f_1(t),\ldots,f_i(t)) \qquad(1\le i\le s,\ 1\le j\le n),
\]
where $P_{ij}$ is a real polynomial in $n+i$ variables. A Pfaffian function relative to this chain is 
\[
F(t)=Q(t,f_1(t),\ldots,f_s(t))\colon U\to\mathbb R
\]
for a real polynomial $Q$. A function on a bounded box $B$ is \emph{restricted Pfaffian} if it is the restriction of such an $F$ defined on an open box $U$ containing $\overline{B}$.
\end{definition}

We use the same terminology on an arbitrary open set $O\subseteq\RR^n$: a Pfaffian chain on $O$ is a tuple of real analytic functions $f_1,\ldots,f_s\colon O\to\RR$ satisfying the same triangular system of equations. Its restriction to any open box contained in $O$ is a Pfaffian chain in the above sense, with the same length and the same polynomials $P_{ij}$.

\begin{definition}
Let $B$ be a bounded box. A set $E\subseteq B$ is \emph{restricted semi-Pfaffian} if it can be
written as a finite union
\[
E=\bigcup_{\nu=1}^{N}
\bigl\{x\in B \mid F_\nu(x)=0,\ 
G_{\nu,j}(x)>0 \text{ for } j=1,\ldots,k_\nu\bigr\},
\]
where all the functions $F_\nu$ and $G_{\nu,j}$ are restrictions to $B$
of Pfaffian functions relative to a single chain defined on an open
box containing $\overline{B}$.  A set $S\subseteq B$ is \emph{restricted sub-Pfaffian} if there are a bounded box $B'\subseteq\RR^k$ and a restricted semi-Pfaffian set $E\subseteq B\times B'$ such that
\[
 S=\{t\in B\mid (t,u)\in E\text{ for some }u\in B'\}=\operatorname{pr}_B(E).
\]
Taking $k=0$ includes every restricted semi-Pfaffian set.
\end{definition}

For presentations we use the cubes $I^n$. Rescaling each interval of positive length, imposing its endpoint conditions by inequalities, and fixing singleton factors by equations gives the cube convention of \cite[Definitions~1.1 and~1.3]{GabrielovVorobjov2001}.

To describe unbounded sets, fix the increasing semialgebraic diffeomorphism $\rho(t)=(1+t/\sqrt{1+t^2})/2$ from $\RR$ onto $]0,1[$, and let $\rho_n=(\rho,\ldots,\rho)\colon \RR^n\to ]0,1[^n$ act coordinatewise.

\begin{definition}
A set $T\subseteq\RR^n$ is \emph{definable in $\RR_{\mathrm{rPfaff}}$} if $\rho_n(T)$ is restricted sub-Pfaffian in $I^n$.
\end{definition}
Restricted sub-Pfaffian sets in the cubes are closed under finite unions, intersections, Cartesian products and coordinate projections. They are also closed under complements relative to the cube. By \cite[\S~2]{GabrielovVorobjov2001}, for each restricted sub-Pfaffian set $S\subseteq I^n$ there is a finite decomposition of $I^n$ into restricted sub-Pfaffian cells compatible with $S$. Each cell lies in $S$ or in $I^n\setminus S$, so $I^n\setminus S$ is a finite union of restricted sub-Pfaffian cells.

Since $\rho_n$ acts coordinatewise, these closure properties carry over to the definable subsets of $\RR^n$. They include all semialgebraic sets, since $\rho_n$ maps semialgebraic sets to semialgebraic sets. Thus they form a structure expanding the real field. This structure is o-minimal: if $T\subseteq\RR$ is definable, then $\rho_1(T)$ is a finite union of points and intervals by one-dimensional cell decomposition. Since $\rho_1$ is an increasing bijection, the same holds for $T$.

In terms of definable sets one has
\[
 \RR_{\mathrm{alg}}\subsetneq\RR_{\mathrm{rPfaff}} \subsetneq\RR_{\mathrm{an}}\subsetneq\RR_{\mathrm{an},\exp},
\]
where $\RR_{\mathrm{alg}}$ and $\RR_{\mathrm{an}}$ denote the semialgebraic and globally subanalytic structures, respectively, and $\RR_{\mathrm{an},\exp}$ also allows the global exponential. For the strict middle inclusion, Pila and Wilkie describe a restricted analytic graph with empty algebraic part whose rational-point count exceeds every polylogarithmic bound along a sequence of heights \cite[p.~593, after Theorem~1.4]{PilaWilkie2006}. Theorem~\ref{thm:pfaffian-counting} therefore excludes this graph from $\RR_{\mathrm{rPfaff}}$.

\subsection{Complexity of Pfaffian presentations}\label{sec:A2}

Throughout $\rho_n:\RR^n\to]0,1[^n$ is the coordinatewise change of variables introduced above.

A \emph{semialgebraic presentation} of a set $S\subseteq\RR^n$ is a
finite Boolean formula defining $S$ with atomic conditions $P_j=0$
or $P_j>0$, where $P_j\in\RR[x_1,\ldots,x_n]$. Its \emph{format}
and \emph{degree} are
\[
  f=n,\qquad d=\sum_j\deg P_j,
\]
where $\deg$ denotes total degree and the sum counts each atomic
occurrence, with zero polynomials contributing $0$.
We say that $S$ has \emph{semialgebraic complexity bounded by
$(\mathfrak f,\mathfrak d)$} if it admits a presentation with
$f\leq\mathfrak f$ and $d\leq\mathfrak d$. A family has bounded
semialgebraic complexity if a single pair works for every member.

We present below the notion of complexity in $\RR_{\mathrm{rPfaff}}$.

\begin{definition}
Let $E\subseteq I^k$ be a restricted semi-Pfaffian set and
$S\subseteq I^m$ a restricted sub-Pfaffian set.

\begin{enumerate}
\item[(i)] \textbf{Semi-Pfaffian presentation.}
A presentation of $E$ consists of a Pfaffian chain $f_1,\ldots,f_s$
on an open neighbourhood of $I^k$ and a finite Boolean formula
defining $E$ in $I^k$ with atoms $F_j(t)=0$ or $F_j(t)>0$, where
\[
  F_j(t)=Q_j\bigl(t,f_1(t),\ldots,f_s(t)\bigr),
  \qquad Q_j\in\RR[t_1,\ldots,t_k,y_1,\ldots,y_s].
\]
Its format and degree are
\[
  f=\max\bigl(\{k,s\}\cup\{\deg P_{ij}:P_{ij}\ne0\}\bigr),
  \qquad d=\sum_j\deg Q_j.
\]
Here $P_{ij}$ are the chain's differential polynomials, $\deg$ is
total degree, and the sum counts every atomic occurrence, with zero
polynomials contributing $0$. For a fixed chain, bounding $f$ is
equivalent to bounding $k$.

\item[(ii)] \textbf{Starred presentation.}
A starred presentation of $S$ is a finite union
\[
  S=\bigcup_{\nu=1}^N \operatorname{pr}_\nu(C_\nu),
\]
where $\operatorname{pr}_\nu:I^{k_\nu}\to I^m$ projects onto the first
$m$ coordinates and $C_\nu$ is one connected component of a
restricted semi-Pfaffian set $E_\nu\subseteq I^{k_\nu}$ with a chosen
presentation of format $f_\nu$ and degree $d_\nu$. The chain is fixed
within each presentation and may vary with $\nu$. The starred format
and degree are
\[
  f_*=\max\{m,f_1,\ldots,f_N\},
  \qquad d_*=\sum_{\nu=1}^N d_\nu.
\]
The degree is counted once per summand, including when the same
$E_\nu$ occurs more than once. The empty union is allowed.

\item[(iii)] \textbf{Filtration.}
For a set $Z\subseteq\RR^m$, write $Z\in\Omega_{\mathfrak f,\mathfrak d}$ if it is $\RR_{\mathrm{rPfaff}}$-definable and $\rho_m(Z)$ admits a starred presentation of format at most $\mathfrak f$ and degree at most $\mathfrak d$. A family
$(Z_\lambda)_{\lambda\in L}$ has \emph{bounded complexity} if one pair $(\mathfrak f,\mathfrak d)$ works for every $\lambda$, with presentations allowed to vary with $\lambda$.
\end{enumerate}
\end{definition}
In the applications, we need complexity bounds for affine images, fibres, and inverse images that are uniform in the coefficients of the affine map and in the point specifying the fibre. We obtain these bounds by imposing a semialgebraic relation before projecting, with the coefficients and the point treated as parameters. The starred presentation also gives direct bounds for finite unions and for the number of connected components.
\begin{proposition}\label{prop:pfaffian-semialgebraic-operations}
\begin{enumerate}[label=\textup{(\roman*)}]
\item Fix a semialgebraic family
$\mathcal R\subseteq\RR^p\times\RR^n\times\RR^m$, where $n,m\ge1$.
For $\lambda\in\RR^p$ and $Y\subseteq\RR^n$, put
\[
 \mathcal R_\lambda[Y]
 =\{v\in\RR^m\mid (\lambda,t,v)\in\mathcal R
                       \text{ for some }t\in Y\}.
\]
For each $\mathfrak f$ there is a polynomial $P$, depending only on
$\mathfrak f$ and $\mathcal R$, such that
\[
 Y\in\Omega_{\mathfrak f,\mathfrak d}
 \quad\Longrightarrow\quad
 \mathcal R_\lambda[Y]\in\Omega_{\mathfrak f+m,P(\mathfrak d)}
 \qquad(\lambda\in\RR^p).
\]

\item Let $\ell\colon\RR^n\to\RR^m$ be affine, let $w\in\RR^m$, and let
$Y\subseteq\RR^n$ and $Z\subseteq\RR^m$ belong to
$\Omega_{\mathfrak f,\mathfrak d}$. The sets
\[
 \ell(Y),\qquad Y\cap\ell^{-1}(\{w\}),\qquad \ell^{-1}(Z)
\]
belong to $\Omega_{\mathfrak f+\max\{n,m\},P_{n,m,\mathfrak f}(\mathfrak d)}$
for a polynomial $P_{n,m,\mathfrak f}$ independent of $\ell$ and $w$.
\end{enumerate}
\end{proposition}

\begin{proof}
For (i), write $\rho_n(Y)=\bigcup_{\nu=1}^N\operatorname{pr}_\nu(C_\nu)$
as a starred presentation, with $C_\nu$ a connected component of
$E_\nu\subseteq I^{k_\nu}$. Let $d_\nu$ be the degree of the presentation
of $E_\nu$, so that $\sum_\nu d_\nu\le\mathfrak d$. Each $d_\nu$ is
positive. A presentation of degree zero has only constant conditions,
so a nonempty $E_\nu$ of degree zero would be $I^{k_\nu}$ and would
project onto all of $I^n$. This is impossible since
$\rho_n(Y)\subseteq]0,1[^n$. Thus $N\le\mathfrak d$.

Let $G_\lambda$ be the image of the fibre $\mathcal R_\lambda$ under
$\rho_n\times\rho_m$, using the passage to cube coordinates of
\cite[\S3, Remark~11]{BinyaminiNovikovZak2024}. The sets $G_\lambda$
form a semialgebraic family, so their defining Boolean formulas
can be chosen with total polynomial degree at most a constant $c$
independent of $\lambda$. The semi-Pfaffian set
\[
 E'_{\nu,\lambda}
 =\{(u,s)\in E_\nu\times I^m\mid
                           (\operatorname{pr}_\nu(u),s)\in G_\lambda\}
\]
has format at most $\mathfrak f+m$ and degree at most $d_\nu+c$.
Every connected component of $E'_{\nu,\lambda}$ has connected image
in $E_\nu$ under $(u,s)\mapsto u$. Keep the components whose image lies
in $C_\nu$. Their projections onto $s$, taken over all $\nu$, give
a starred presentation of $\rho_m(\mathcal R_\lambda[Y])$.

By \cite[Fact~17]{BinyaminiVorobjov2022}, the number of components of
$E'_{\nu,\lambda}$ is at most $B(d_\nu+c)$ for a nondecreasing polynomial
$B$ depending only on $\mathfrak f+m$. The starred degree of the new
presentation is therefore at most
\[
 \sum_\nu (d_\nu+c)B(d_\nu+c)
 \le (1+c)\mathfrak d\,B(\mathfrak d+c).
\]
This proves (i). For (ii), use the relations $v=\ell(t)$,
$v=t$ with $\ell(t)=w$, and $t=\ell(v)$, with $Z$ as the input set
in the last case. The coefficients of $\ell$ and the coordinates of
$w$ are parameters of these semialgebraic families.
\end{proof}

\begin{proposition}\label{prop:pfaffian-unions-components}
\begin{enumerate}[label=\textup{(\roman*)}]
\item If $Y_j\subseteq\RR^n$ belongs to
$\Omega_{\mathfrak f_j,\mathfrak d_j}$ for $1\le j\le k$, then
\[
 \bigcup_{j=1}^k Y_j
 \in\Omega_{\max_j\mathfrak f_j,\,\sum_j\mathfrak d_j}.
\]
\item If $Y\subseteq\RR^n$, with $n\ge1$, belongs to
$\Omega_{\mathfrak f,\mathfrak d}$, then $Y$ has at most
$\mathfrak d$ connected components. In particular, if $Y$ is finite,
then $\#Y\le\mathfrak d$.
\end{enumerate}
\end{proposition}

\begin{proof}
For (i), combine the starred presentations of the $\rho_n(Y_j)$.
For (ii), each projected component in a starred presentation of
$\rho_n(Y)$ is connected. As in the proof of
Proposition~\ref{prop:pfaffian-semialgebraic-operations}(i), there are
at most $\mathfrak d$ such terms. Since $\rho_n$ is a homeomorphism,
the same bound holds for the number of connected components of $Y$.
\end{proof}

\subsection{Integrating algebraic differentials on curve charts}\label{app:AJ-chart-bound}

A nonzero holomorphic differential on a smooth projective curve $X$ has no algebraic primitive. Indeed, such a primitive would give a meromorphic function on a finite cover of $X$ whose differential is holomorphic. The function would have no poles and would therefore be constant. We show how the algebraic equations of a chart nevertheless bound the restricted sub-Pfaffian complexity of a primitive on that chart.

Fix a chart $\chi=\chi_j\colon V_j\to X$ from Lemma~\ref{lem:AJ-local-lifts} and put $V=V_j$ and $K=\overline{D_j}$. Let $F=(F_1,\ldots,F_g)$ be a primitive on $V$ of the pullbacks of holomorphic differentials $\eta_1,\ldots,\eta_g$ on $X$. Write $dF_k=h_k(t)\,dt$. We first bound the equations of the $h_k$, then construct real Pfaffian chains for the primitives. All chain bounds refer to the length and the degrees of the differential polynomials.

\begin{lemma}\label{lem:AJ-form-equations}
Each $h_k$ satisfies an irreducible equation $P_k(t,h_k(t))=0$ of total degree bounded in terms of $g$.
\end{lemma}

\begin{proof}
Let $w_1,\ldots,w_n$ be the affine coordinates of $\chi$, with $n=3^g-1$. By Lemma~\ref{lem:AJ-charts}, each $w_i$ has an irreducible equation of degree at most $D=D(g)$. The field $\CC(t)(w_1,\ldots,w_n)$ therefore has degree $e\le D^n$ over $\CC(t)$. On its smooth projective curve $Y$, the function $t$ gives a map of degree $e$ to $\PP^1$, and the $w_i$ define a map $f\colon Y\to X$ since $X$ is projective.

Let $\Sigma\subset\CC$ consist of the zeros of the leading coefficients and discriminants of the coordinate equations in their dependent variable. Its size is bounded in terms of $n,D$. Over a small disc disjoint from $\Sigma$ the roots of each equation are disjoint holomorphic sections. Hence the sheets specified by their tuples are unramified there. At a point over $a\in\Sigma$ of ramification index $r$, the form $dt$ has a zero of order $r-1$. Over infinity it has poles. Since the indices over each $a$ sum to $e$, the meromorphic function $h_k=f^*\eta_k/dt$, when nonconstant, satisfies
\[
 \deg(h_k)_\infty\le \deg(dt)_0\le e\,\#\Sigma.
\]
The two projections of the image of $(t,h_k)$ in $\PP^1\times\PP^1$ bound the degrees of its irreducible equation in $W$ and $T$ by $e$ and $\deg(h_k)_\infty$, respectively. For constant $h_k$ take $P_k=W-h_k$.
\end{proof}

\begin{lemma}\label{lem:AJ-simple-equation}
Let $P\in\CC[T,W]$ be irreducible of degree at most $d$ and of positive $W$-degree. Let $E_P$ be the zeros of its leading coefficient or discriminant in $W$. There is a finite relatively closed semialgebraic cover of $\CC\setminus E_P$ with the following property. For any holomorphic root $h$ on an open set $U$ and any member $S$ of the cover, $\Re h,\Im h$ belong to a Pfaffian chain on a neighbourhood of $S\cap U$ in $U$. The chain bounds, the size of the cover and its presentation degrees depend only on $d$.
\end{lemma}

\begin{proof}
Put $t=x+iy$. For a real polynomial $Q(x,y,Y)$ with $R=\operatorname{Res}_Y(Q,Q_Y)\ne0$, the resultant identity $BQ_Y+CQ=R$ gives, at a real analytic root $p$ and wherever $R(x,y)\ne0$,
\[
 \partial_\alpha p=-B(x,y,p)Q_\alpha(x,y,p)/R,\qquad \alpha=x,y .
\]
Thus $1/R,p$ form a chain. The Sylvester matrix bounds the degrees in terms of $\deg Q$ \cite[\S3.1, Lemma~3.2 and (9)]{BinyaminiNovikovYakovenko2011}.

Outside $E_P$, write $z_1,\ldots,z_m$ for the distinct roots of $P(t,W)$ and $c(t)$ for its leading coefficient. For $|\xi|=1$, the number $p=\Re(\xi h)$ is a root of
\[
 Q_\xi(x,y,Y)=|c(t)|^{2m}\prod_{a,b=1}^m(2Y-\xi z_a-\bar\xi\bar z_b).
\]
It has bounded degree, since it is the resultant in $W$ of $P(t,W)$ and $\bar\xi^{\,m}\overline P(\bar t,(2Y-\xi W)/\bar\xi)$, with $\overline P$ denoting coefficientwise conjugation. Its coefficients are real because conjugation interchanges the factors indexed by $(a,b)$ and $(b,a)$.

At fixed $t$, equality of the roots indexed by two distinct pairs requires $\xi^2(z_a-z_{a'})=-(\bar z_b-\bar z_{b'})$, which excludes at most two phases per pair of pairs. Fix more than $2\binom{d^2}{2}$ unit phases and write $R_\xi=\operatorname{Res}_Y(Q_\xi,\partial_YQ_\xi)$. The sets on which $|R_\xi|$ is largest among these phases cover $\CC\setminus E_P$ and lie in $\{R_\xi\ne0\}$. There the first calculation gives a chain for $p$. If $q=\Im(\xi h)$, the Cauchy--Riemann equations give $dq=-p_y\,dx+p_x\,dy$, so $q$ can be appended to the same chain. Taking real linear combinations recovers $\Re h,\Im h$.
\end{proof}

We use the closed-cube convention of \S\ref{sec:A2}. If $H\colon I^2\to\RR^m$ has coordinates in a bounded chain on a neighbourhood of $I^2$, then $H(I^2)$ has bounded complexity. Indeed, the graph of $u\mapsto\rho_m(H(u))$ over $I^2$ is connected and has a bounded semi-Pfaffian presentation by substitution in the semialgebraic formula for $\rho_m$. Its projection gives one summand of a starred presentation.

\begin{lemma}\label{lem:AJ-regular-piece}
Let $S\subset O\subset V$, where $S$ is compact semialgebraic of presentation degree at most $b$ and $O$ is open. If the real and imaginary parts of the $h_k$ belong to a common Pfaffian chain on $O$, the format and degree of $\operatorname{graph}(F|_S)$ are bounded in terms of $b,g$ and the chain bounds.
\end{lemma}

\begin{proof}
We cover $S$ by images of closed squares contained in $O$. Take the square-free product of the nonconstant factors in a presentation of $S$ and denote its part of positive $y$-degree, after removing factors in $x$ alone, by $Q(x,y)$. Cut the $x$-axis at the zeros of the removed factors and, when $Q$ has positive $y$-degree, at the zeros of its leading coefficient and discriminant. Over each remaining interval the real roots of $Q$ are disjoint analytic sections. The defining polynomials have constant sign on each section and on each intervening band. On each vertical cut one obtains a one-variable sign condition. The number of all these cells is bounded in terms of $b$.

Consider a band of $S$ with boundary sections $f_-,f_+$ over $(l,r)$. These bounded semialgebraic functions have limits at $l,r$. Since $S$ is closed, the segment joining the two limits at $l$ lies in $S$. A closed rectangle in $O$ containing the segment in its interior therefore covers the band near $l$. Use a second rectangle at $r$. The middle part over a closed interval $[l',r']\subset(l,r)$ is covered by the map
\[
 (u,v)\longmapsto x+i\bigl((1-v)f_-(x)+vf_+(x)\bigr),\qquad x=l'+(r'-l')u,\quad (u,v)\in I^2.
\]
The resultant calculation above gives bounded chains for $f_-,f_+$ on a neighbourhood of $[l',r']$. For a section take $f_-=f_+$. Rectangles and cells on the vertical cuts are covered by affine maps into $O$, using the closures of the vertical cells in $S$.

Each resulting map $\phi$ extends to a neighbourhood of $I^2$ with values in $O$. Append the real and imaginary parts of $F_k$ to the chain on $O$ using $dF_k=h_k\,dt$. Placing the chain of $\phi$ first, the chain rule gives bounded chains for $(\phi,F\circ\phi)$. The square construction bounds their images. Their union intersected with $S\times\CC^g$ is precisely $\operatorname{graph}(F|_S)$, so Propositions~\ref{prop:pfaffian-semialgebraic-operations}(i) and~\ref{prop:pfaffian-unions-components}(i) give the bound.
\end{proof}

Put $E=\bigcup_k E_{P_k}$. Its cardinality is bounded in terms of $g$ by Lemma~\ref{lem:AJ-form-equations}. At $a\in E$ a coefficient can be holomorphic even when its equation has a multiple root, as happens for $t\sqrt{1+t}$ at $0$. We use a local coordinate on $X$ at $\chi(a)$.

\begin{lemma}\label{lem:AJ-exceptional-square}
For each $a\in E\cap K$ there is a closed square $T_a\subset V$ with $a$ in its interior such that $\operatorname{graph}(F|_{T_a})$ has format and degree bounded solely in terms of $g$.
\end{lemma}

\begin{proof}
Put $p=\chi(a)$ and $\delta=\deg X=3g$ in the chosen projective model. A general hyperplane through $p$ avoids the finitely many points at infinity and meets $X$ transversely, by Bertini away from $p$ and by the tangent-line criterion at $p$. Its affine equation $s$ thus has a zero fibre consisting of $\delta$ distinct points $p_i$, including $p$. Write $\eta_k=\beta_k\,ds$. All $\beta_k$ are regular at the $p_i$. Choose an affine linear function $y$ such that each of $y,y+\beta_1,\ldots,y+\beta_g$ separates the $p_i$. Each forbidden equality excludes one proper affine hyperplane of choices.

For each of these functions $w$, the equation $B(s,w)=0$ of its image has $W$-degree at most $\delta$. Its $s$-degree is at most $\deg(w)_\infty\le 3\delta+2g-2$, since $\deg(y)_\infty\le\delta$ and $\deg(\beta_k)_\infty\le\deg(ds)_0\le 2g-2+2\delta$. Since $B$ is irreducible of positive $W$-degree, $B(0,W)$ is nonzero. Its roots include the $\delta$ distinct values $w(p_i)$. Thus all these roots are simple. On the inverse sheet of $s$ through $p$, the resultant chosen at $s=0$ in Lemma~\ref{lem:AJ-simple-equation} remains nonzero nearby. Taking the differences $(y+\beta_k)-y$ gives bounded chains for all $\beta_k$ on a common neighbourhood of $0$.

On a closed square about $0$ inside this neighbourhood take the primitive $G$ with $dG_k=\beta_k\,ds$ and $G(0)=F(a)$. Appending $G$ to the chain bounds its graph on the square. Take $T_a$ small enough that $\chi(T_a)$ lies on the chosen sheet over this square. Equality of differentials and of values at $a$ gives $F=G\circ s\circ\chi$ on $T_a$. The graph of $s\circ\chi|_{T_a}$ has bounded semialgebraic complexity by Lemma~\ref{lem:AJ-charts}, since $s$ is affine linear. Pulling back the graph of $G$ by this relation gives the assertion by Proposition~\ref{prop:pfaffian-semialgebraic-operations}(i).
\end{proof}

\begin{lemma}\label{lem:AJ-chart-compact-graph}
The graph of $F|_K$ has restricted sub-Pfaffian format and degree bounded solely in terms of $g$.
\end{lemma}

\begin{proof}
Remove from $K$ the interiors of the squares $T_a$ for $a\in E\cap K$. The compact remainder is disjoint from $E$. Intersect it with one member of each of the $g$ covers in Lemma~\ref{lem:AJ-simple-equation}, taking all choices. This gives boundedly many compact semialgebraic pieces of bounded presentation degree, since the covers, the number of squares and the radial and linear inequalities defining $K$ are all bounded in terms of $g$. On each piece the $g$ chains can be concatenated on a common open neighbourhood in $V$. Lemma~\ref{lem:AJ-regular-piece} bounds the graph there.

The remaining points lie in the squares of Lemma~\ref{lem:AJ-exceptional-square}. Restrict their graphs to $K\times\CC^g$ and take the union with the preceding graphs. Propositions~\ref{prop:pfaffian-semialgebraic-operations}(i) and~\ref{prop:pfaffian-unions-components}(i) give the asserted bound.
\end{proof}

\subsection{Rational points of bounded height}
\label{app:rational-points}

For \(z=(z_1,\ldots,z_m)\in\mathbb{Q}^m\), with \(m\geq1\), write
\(z_j=a_j/b_j\) in lowest terms with \(b_j>0\), and define
\[
  H(z)=\max_{1\leq j\leq m}\max\{|a_j|,b_j\}.
\]
In particular, \(H(z)=\max\{1,\|z\|_\infty\}\) for
\(z\in\mathbb{Z}^m\). We measure height in the original coordinates
on \(\mathbb{R}^m\).

For a definable set \(Z\subseteq\mathbb{R}^m\), its \emph{algebraic part}
\(Z^{\mathrm{alg}}\) is the union of all connected positive-dimensional
semialgebraic subsets of \(Z\). Its \emph{transcendental part} is
\(Z^{\mathrm{trans}}=Z\setminus Z^{\mathrm{alg}}\).
The Pila--Wilkie theorem bounds the number of rational points of height
at most \(H\) in \(Z^{\mathrm{trans}}\) by
\(O_{Z,\varepsilon}(H^\varepsilon)\) for every \(\varepsilon>0\)
\cite[Theorem~1.8]{PilaWilkie2006}.
For restricted sub-Pfaffian sets, the following theorem gives a
polylogarithmic bound uniform in the format and degree.

\begin{theorem}[{\cite[Theorem~1]{BinyaminiNovikovZak2024}}]
\label{thm:pfaffian-counting}
For each \(\mathfrak f\) there is a polynomial \(Q_{\mathfrak f}\)
such that, for every \(Z\subseteq\mathbb{R}^m\) in
\(\Omega_{\mathfrak f,\mathfrak d}\) and every \(H\geq2\),
\[
  \#\{z\in Z^{\mathrm{trans}}\cap\mathbb{Q}^m\mid H(z)\leq H\}
  \leq Q_{\mathfrak f}(\mathfrak d,\log H).
\]
\end{theorem}

In particular, for fixed \(\mathfrak f\) and \(\mathfrak d\), the bound
has the form \(C_{\mathfrak f,\mathfrak d}(1+\log H)^{a(\mathfrak f)}\),
uniformly over all \(Z\in\Omega_{\mathfrak f,\mathfrak d}\).

A \emph{basic block} in \(\mathbb{R}^m\) is a nonempty connected
definable \(C^1\) submanifold \(B\) contained in a connected
semialgebraic \(C^1\) submanifold \(S\) of the same dimension.
Thus \(B\) is relatively open in \(S\), and a block of dimension zero
consists of a single point.

\begin{theorem}[{\cite[Theorem~2]{BinyaminiNovikovZak2024}}]
\label{thm:pfaffian-block-counting}
For each \(\mathfrak f\) there is a polynomial \(R_{\mathfrak f}\)
with the following property. Let \(Z\subseteq\mathbb{R}^m\) belong to
\(\Omega_{\mathfrak f,\mathfrak d}\), and let \(H\geq2\).
There are basic blocks \(B_1,\ldots,B_s\) contained in \(Z\) such that
\[
  \{z\in Z\cap\mathbb{Q}^m\mid H(z)\leq H\}
  \subseteq\bigcup_{i=1}^s B_i,
  \qquad
  s\leq R_{\mathfrak f}(\mathfrak d,\log H).
\]
\end{theorem}

\begin{remark}
Binyamini--Vorobjov fix a Pfaffian chain in their setup
\cite[\S~1.1]{BinyaminiVorobjov2022}. For a starred presentation of
\(\rho_m(Z)\), put
\[
  Z_\nu=\rho_m^{-1}\bigl(\operatorname{pr}_\nu(C_\nu)\bigr),
  \qquad Z=\bigcup_{\nu=1}^N Z_\nu.
\]
Each \(Z_\nu\) uses a single chain, and the ambient dimension,
chain length, and differential degrees are bounded by \(\mathfrak f\).
In the formula-based convention of
\cite[\S~3, Remark~11]{BinyaminiNovikovZak2024}, the condition
\(u\in\operatorname{pr}_\nu(C_\nu)\) is a single atomic predicate
in the sense of \cite[Definition~7]{BinyaminiVorobjov2022}.
The counting estimates therefore apply to each \(Z_\nu\) with
uniform format bounds and presentation degree at most \(\mathfrak d\).

The block covers of the \(Z_\nu\) together cover the rational points
of \(Z\) of height at most \(H\). For the transcendental-point count,
we use \(Z^{\mathrm{trans}}\cap Z_\nu\subseteq Z_\nu^{\mathrm{trans}}\).
By the proof of
Proposition~\ref{prop:pfaffian-semialgebraic-operations}(i),
there are at most \(\mathfrak d\) summands. Summing the estimates
introduces at most a factor \(\mathfrak d\), which is absorbed into
the polynomials in the two theorems.
\end{remark}

\begin{corollary}\label{cor:pfaffian-block-images}
Let \(Z\subseteq\RR^m\) belong to \(\Omega_{\mathfrak f,\mathfrak d}\),
and let \(\ell\colon\RR^m\to\RR^n\) be a real linear map.
If \(\ell(Z)^{\mathrm{alg}}=\varnothing\), then for every \(H\geq2\),
\begin{equation}\label{eq:pfaffian-block-images}
  \#\{\ell(z)\mid z\in Z\cap\QQ^m,\ H(z)\leq H\}
  \leq R_{\mathfrak f}(\mathfrak d,\log H),
\end{equation}
where \(R_{\mathfrak f}\) is the polynomial in
Theorem~\ref{thm:pfaffian-block-counting}.
\end{corollary}

\begin{proof}
By Theorem~\ref{thm:pfaffian-block-counting}, the rational points of
\(Z\) of height at most \(H\) are covered by at most
\(R_{\mathfrak f}(\mathfrak d,\log H)\) basic blocks contained in \(Z\).
It suffices to show that \(\ell\) is constant on each block.

Let \(B\) be one of these blocks, relatively open in a semialgebraic
\(C^1\) submanifold \(S\). For \(p\in B\), choose an open ball \(U\)
about \(p\) such that \(S\cap U\subseteq B\). The connected component
of \(S\cap U\) containing \(p\) is a semialgebraic neighbourhood of
\(p\) in \(B\). Its image under \(\ell\) is a connected semialgebraic
subset of \(\ell(Z)\), so it is a single point by the hypothesis
\(\ell(Z)^{\mathrm{alg}}=\varnothing\). Thus \(\ell\) is locally
constant on \(B\), and hence constant by connectedness.
Each block contributes at most one value to
\eqref{eq:pfaffian-block-images}.
\end{proof}

\phantomsection\addcontentsline{toc}{section}{References}
\bibliographystyle{plainurl}
\bibliography{uniform_bound}

\begin{thebibliography}{10}

\bibitem{BinyaminiNovikov2019}
G.~Binyamini and D.~Novikov.
\newblock Complex cellular structures.
\newblock {\em Annals of Mathematics}, 190(1):145--248, 2019.

\bibitem{BinyaminiNovikov2023}
G.~Binyamini and D.~Novikov.
\newblock Tameness in geometry and arithmetic: beyond o-minimality.
\newblock In {\em Proceedings of the International Congress of Mathematicians
  2022}, volume~3, pages 1440--1461, Berlin, 2023. EMS Press.

\bibitem{BinyaminiNovikovYakovenko2011}
G.~Binyamini, D.~Novikov, and S.~Yakovenko.
\newblock Quasialgebraic functions.
\newblock In Teresa Crespo and Zbigniew Hajto, editors, {\em Algebraic Methods
  in Dynamical Systems}, volume~94 of {\em Banach Center Publications}, pages
  61--81. Institute of Mathematics, Polish Academy of Sciences, Warsaw, 2011.
\newblock \href {https://doi.org/10.4064/bc94-0-3}
  {\path{doi:10.4064/bc94-0-3}}.

\bibitem{BinyaminiNovikovZak2024}
G.~Binyamini, D.~Novikov, and B.~Zak.
\newblock Wilkie's conjecture for {Pfaffian} structures.
\newblock {\em Annals of Mathematics}, 199(2):795--821, 2024.

\bibitem{BinyaminiVorobjov2022}
G.~Binyamini and N.~Vorobjov.
\newblock Effective cylindrical cell decompositions for restricted
  sub-{Pfaffian} sets.
\newblock {\em International Mathematics Research Notices}, 2022(5):3493--3510,
  2022.
\newblock Numbering cited from the accepted manuscript, arXiv:2004.06411v2.

\bibitem{BirkenhakeLange2004}
C.~Birkenhake and H.~Lange.
\newblock {\em Complex Abelian Varieties}, volume 302 of {\em Grundlehren der
  mathematischen Wissenschaften}.
\newblock Springer-Verlag, Berlin, second edition, 2004.

\bibitem{Corvaja1997}
P.~Corvaja.
\newblock Autour du th{\'e}or{\`e}me de {Roth}.
\newblock {\em Monatshefte f{\"u}r Mathematik}, 124(2):147--175, 1997.
\newblock \href {https://doi.org/10.1007/BF01300617}
  {\path{doi:10.1007/BF01300617}}.

\bibitem{CorvajaZannier2008}
P.~Corvaja and U.~Zannier.
\newblock Some cases of {Vojta}'s conjecture on integral points over function
  fields.
\newblock {\em J. Algebraic Geom.}, 17(2):295--333, 2008.

\bibitem{CorvajaZannierZucconi2026}
P.~Corvaja, U.~Zannier, and F.~Zucconi.
\newblock A note on singular points of curves on abelian varieties.
\newblock {\em Algebraic Geometry}, 2026.
\newblock To appear.

\bibitem{Demailly2012}
J.-P. Demailly.
\newblock {Complex Analytic and Differential Geometry}.
\newblock Book manuscript, version of June 21, 2012.
\newblock URL:
  \url{https://www-fourier.univ-grenoble-alpes.fr/~demailly/manuscripts/agbook.pdf}.

\bibitem{DimcaGreuel2018}
A.~Dimca and G.-M. Greuel.
\newblock On 1-forms on isolated complete intersection curve singularities.
\newblock {\em Journal of Singularities}, 18:114--118, 2018.

\bibitem{DolgachevLehavi2008}
I.~V. Dolgachev and D.~Lehavi.
\newblock On isogenous principally polarized abelian surfaces.
\newblock In {\em Curves and Abelian Varieties}, volume 465 of {\em
  Contemporary Mathematics}, pages 51--69. American Mathematical Society,
  Providence, RI, 2008.

\bibitem{FarkasKra1992}
H.~M. Farkas and I.~Kra.
\newblock {\em Riemann Surfaces}, volume~71 of {\em Graduate Texts in
  Mathematics}.
\newblock Springer-Verlag, New York, second edition, 1992.

\bibitem{Forster1981}
Otto Forster.
\newblock {\em Lectures on {Riemann} Surfaces}, volume~81 of {\em Graduate
  Texts in Mathematics}.
\newblock Springer-Verlag, New York, 1981.

\bibitem{GabrielovVorobjov2001}
A.~Gabrielov and N.~Vorobjov.
\newblock Complexity of cylindrical decompositions of sub-{Pfaffian} sets.
\newblock {\em J. Pure Appl. Algebra}, 164:179--197, 2001.

\bibitem{GalateauMartinez2024}
A.~Galateau and C.~Mart{\'i}nez.
\newblock A bound for the torsion on subvarieties of abelian varieties.
\newblock {\em Transactions of the American Mathematical Society}, 377(3),
  2024.

\bibitem{Gao2026}
G.~Gao.
\newblock {GCD} and {ABC} inequalities for abelian varieties over function
  fields.
\newblock Version 1, October 14, 2026.
\newblock \href {https://arxiv.org/abs/2610.20379} {\path{arXiv:2610.20379}}.

\bibitem{GaoGeKuhne2026}
Z.~Gao, T.~Ge, and L.~K{\"u}hne.
\newblock The uniform {Mordell--Lang} conjecture.
\newblock {\em Publications Math\'ematiques de l'IH\'ES}, 143:189--235, 2026.

\bibitem{GreuelLossenShustin2007}
G.-M. Greuel, C.~Lossen, and E.~Shustin.
\newblock {\em Introduction to Singularities and Deformations}.
\newblock Springer Monographs in Mathematics. Springer, Berlin, 2007.

\bibitem{GreuelPfister2023}
G.-M. Greuel and G.~Pfister.
\newblock On delta for parameterized curve singularities.
\newblock {\em Journal of Algebra}, 615:151--169, 2023.

\bibitem{HabeggerPila2016}
P.~Habegger and J.~Pila.
\newblock O-minimality and certain atypical intersections.
\newblock {\em Ann. Sci. {\'E}c. Norm. Sup{\'e}r. (4)}, 49(4):813--858, 2016.

\bibitem{Heintz1983}
J.~Heintz.
\newblock Definability and fast quantifier elimination in algebraically closed
  fields.
\newblock {\em Theoretical Computer Science}, 24(3):239--277, 1983.

\bibitem{Kuhne2024}
L.~K{\"u}hne.
\newblock Equidistribution in families of abelian varieties and uniformity.
\newblock Version 4, December 23, 2024.
\newblock First version 2021.
\newblock \href {https://arxiv.org/abs/2101.10272v4}
  {\path{arXiv:2101.10272v4}}.

\bibitem{Laurent1991}
M.~Laurent.
\newblock Sur quelques r{\'e}sultats r{\'e}cents de transcendance.
\newblock In Gilles Lachaud, editor, {\em Journ{\'e}es arithm{\'e}tiques de
  {Luminy}, 17--21 juillet 1989}, number 198-199-200 in Ast{\'e}risque, pages
  209--230. Soci{\'e}t{\'e} Math{\'e}matique de France, 1991.
\newblock \href {https://doi.org/10.24033/ast.93} {\path{doi:10.24033/ast.93}}.

\bibitem{Masser1984}
D.~W. Masser.
\newblock Small values of the quadratic part of the {N{\'e}ron--Tate} height on
  an abelian variety.
\newblock {\em Compositio Mathematica}, 53(2):153--170, 1984.

\bibitem{MilneAbelian1986}
J.~S. Milne.
\newblock Abelian varieties.
\newblock In G.~Cornell and J.~H. Silverman, editors, {\em Arithmetic Geometry
  (Storrs, Conn., 1984)}, pages 103--150. Springer, New York, 1986.

\bibitem{NoguchiWinkelmann2004}
J.~Noguchi and J.~Winkelmann.
\newblock Bounds for curves in abelian varieties.
\newblock {\em J. Reine Angew. Math.}, 572:27--47, 2004.

\bibitem{NoguchiWinkelmannYamanoi2004}
J.~Noguchi, J.~Winkelmann, and K.~Yamanoi.
\newblock The second main theorem for holomorphic curves into semi-abelian
  varieties {II}.
\newblock arXiv version, 2004.

\bibitem{PeterzilStarchenko2013}
Y.~Peterzil and S.~Starchenko.
\newblock Definability of restricted theta functions and families of abelian
  varieties.
\newblock {\em Duke Mathematical Journal}, 162(4):731--765, 2013.

\bibitem{Pham1973}
F.~Pham.
\newblock Courbes discriminantes des singularit{\'e}s planes d'ordre~$3$.
\newblock In {\em Singularit{\'e}s {\`a} Carg{\`e}se}, number 7--8 in
  Ast{\'e}risque, pages 363--391. Soci{\'e}t{\'e} math{\'e}matique de France,
  1973.

\bibitem{PilaWilkie2006}
J.~Pila and A.~J. Wilkie.
\newblock The rational points of a definable set.
\newblock {\em Duke Mathematical Journal}, 133(3):591--616, 2006.

\bibitem{Remond2000Lang}
G.~R{\'e}mond.
\newblock D{\'e}compte dans une conjecture de {Lang}.
\newblock {\em Invent. Math.}, 142:513--545, 2000.

\bibitem{SchnellAbelianVarieties}
C.~Schnell.
\newblock {Abelian Varieties}.
\newblock Lecture notes, Stony Brook University.
\newblock URL:
  \url{https://www.math.stonybrook.edu/~cschnell/pdf/notes/abelian-varieties.pdf}.

\bibitem{SchulzePillot2020}
R.~Schulze-Pillot.
\newblock Lecture notes on quadratic forms and their arithmetic, 2020.
\newblock Version 2, revised March 2021.
\newblock \href {https://arxiv.org/abs/2008.12847} {\path{arXiv:2008.12847}}.

\bibitem{Silverman2005}
J.~H. Silverman.
\newblock Generalized greatest common divisors, divisibility sequences, and
  {Vojta's} conjecture for blowups.
\newblock {\em Monatshefte f{\"u}r Mathematik}, 145(4):333--350, 2005.
\newblock \href {https://arxiv.org/abs/math/0407415}
  {\path{arXiv:math/0407415}}.

\bibitem{Sombra1997}
M.~Sombra.
\newblock Bounds for the {Hilbert} function of polynomial ideals and for the
  degrees in the {Nullstellensatz}.
\newblock {\em Journal of Pure and Applied Algebra}, 117--118:565--599, 1997.

\bibitem{Teissier1982}
B.~Teissier.
\newblock Vari{\'e}t{\'e}s polaires. {II}. {Multiplicit{\'e}s} polaires,
  sections planes, et conditions de {Whitney}.
\newblock In {\em Algebraic Geometry (La R{\'a}bida, 1981)}, volume 961 of {\em
  Lecture Notes in Mathematics}, pages 314--491. Springer, Berlin, 1982.

\bibitem{StacksProjectTag0C1R}
{The Stacks Project Authors}.
\newblock The {Stacks Project}, {Tag} {0C1R}.
\newblock URL: \url{https://stacks.math.columbia.edu/tag/0C1R}.

\bibitem{VandenDries1998}
L.~van~den Dries.
\newblock {\em Tame Topology and O-minimal Structures}, volume 248 of {\em
  London Mathematical Society Lecture Note Series}.
\newblock Cambridge University Press, 1998.

\bibitem{Vojta1998}
P.~Vojta.
\newblock A more general {$abc$} conjecture.
\newblock {\em Int. Math. Res. Not.}, (21):1103--1116, 1998.

\bibitem{Yamanoi2015}
K.~Yamanoi.
\newblock Holomorphic curves in algebraic varieties of maximal {Albanese}
  dimension.
\newblock {\em International Journal of Mathematics}, 26(6):1541006, 2015.
\newblock 45 pages.

\bibitem{YuYuanZhou2026}
J.~Yu, X.~Yuan, and S.~Zhou.
\newblock Quantitativity on the number of rational points in the {Mordell}
  conjecture, 2026.
\newblock Preprint, arXiv:2602.01820.

\end{thebibliography}
\Addresses

\end{document}